\documentclass[11pt,a4paper]{amsart}
\usepackage[T1]{fontenc}
\usepackage{amssymb,mathtools}

\usepackage[looser]{newpxtext}
\usepackage[smallerops]{newpxmath}
\usepackage{xcolor}
\usepackage{microtype}
\usepackage{enumitem}

\usepackage{geometry}

\usepackage{comment}

\usepackage{multirow}
\usepackage{graphicx}
\usepackage[hidelinks,pagebackref]{hyperref}
\renewcommand*{\backref}[1]{}
\renewcommand*{\backrefalt}[4]{%
\ifcase #1
Not cited%
\or
(Cited on page~#2)%
\else
(Cited on pages~#2)%
\fi
}

\allowdisplaybreaks

\newtheorem{theorem}{Theorem}[section]
\newtheorem{proposition}[theorem]{Proposition}
\newtheorem{lemma}[theorem]{Lemma}
\newtheorem{corollary}[theorem]{Corollary}

\newtheorem{maintheorem}{Theorem}

\theoremstyle{definition}

\newtheorem{example}[theorem]{Example}
\newtheorem{question}[theorem]{Question}
\theoremstyle{remark}
\newtheorem{remark}[theorem]{Remark}

\usepackage{etoolbox}
\makeatletter
\patchcmd{\@settitle}
    {\uppercasenonmath\@title}
    {}
    {}{\typeout{failed}}
\patchcmd{\@setauthors}
    {\MakeUppercase{\authors}}
    {\authors}
    {}{\typeout{failed}}
\makeatother

\DeclareMathOperator{\Rec}{Rec}
\DeclareMathOperator{\Orb}{Orb}

\newcommand{\cf}{\mathcal F}
\newcommand{\cl}[1]{\overline{#1}}
\newcommand{\bs}{\boldsymbol}
\newcommand{\RecF}{\operatorname{Rec}_{\cf}}

\title{Weighted Recurrence for Linear Operators}

\author[J. Li]{Jian Li}
\address[J. Li]{Institute for  Mathematical Sciences and Artificial Intelligence \& Department of Mathematics,
	Shantou University, Shantou, 515821, Guangdong, China}
\email{lijian09@mail.ustc.edu.cn}
\urladdr{https://orcid.org/0000-0002-8724-3050}

\author[Y. Ruan]{Yonghang Ruan}
\address[Y. Ruan]{Department of Mathematics,
	Shantou University, Shantou, 515821, Guangdong, China}
\email{yonghangruan@outlook.com}
\urladdr{https://orcid.org/0009-0000-2190-6627}

\author[Y. Yang]{Yini Yang}
\address[Y. Yang]{Department of Mathematics,
	Shantou University, Shantou, 515821, Guangdong, China}
\email{ynyangchs@foxmail.com}
\urladdr{https://orcid.org/0000-0001-6564-2213}

\date{\today}


\begin{document}

\begin{abstract}
We characterize the complex sequences $(\lambda_n)_n$ for which $(\lambda_n T^n)_n$ and $T$ share the same recurrent vectors for every continuous linear operator $T$ on complex topological vector spaces. 
This holds if and only if $\lambda_n\to 1$ along IP$^*$ and $|\lambda_n|\to1$ along the nonzero terms.
We also obtain corresponding characterizations for reiterative recurrence, U-frequent recurrence, piecewise syndetic recurrence, IP$^*$-recurrence and $\Delta^*$-recurrence.
For a Furstenberg family $\mathcal{F}$ consisting of infinite sets and having the CuSP property, we prove that if a complex sequence $(\lambda_n)_n$ is asymptotic to a bounded distal sequence with initial value $1$, then every $\mathcal{F}$-recurrent vector remains $\cf$-recurrent under the corresponding weighting.
If, in addition, $|\lambda_n|\to1$ along the nonzero terms, then weighted $\mathcal{F}$-recurrence is equivalent to $\mathcal{F}$-recurrence.
\end{abstract}

\maketitle

\section{Introduction}

Let $T$ be an \emph{operator} (i.e., a continuous linear self-map) on a complex topological vector space $X$, where all topological vector spaces are understood to be Hausdorff.
A vector $x\in X$ is called a \emph{hypercyclic vector} of $T$ if its orbit $\{T^nx\colon n\in\mathbb N_0\}$ is dense in $X$.
Denote the set of hypercyclic vectors by $\operatorname{HC}(T)$.
We say that $T$ is a \emph{hypercyclic operator} if $\operatorname{HC}(T)\neq\emptyset$. 
Hypercyclic operators are important objects of study in linear dynamics.
We refer the reader to~\cite{BM09} and \cite{GEP11} for comprehensive treatments of linear dynamics. 
The study of weighted orbits arises from the rotation problem for hypercyclic operators.
Let $\mathbb T=\{z\in\mathbb C\colon |z|=1\}$. 
Le\'on and M\"uller established in \cite{LM04} the following rotation invariance result for operators on complex Banach spaces.
Their proof can be adapted to complex topological vector spaces.

\begin{theorem}[{\cite[Corollary~3]{LM04}}]
Let $T$ be an operator on a complex topological vector space $X$. 
Then for every $\lambda\in\mathbb T$, one has
\[
    \operatorname{HC}(T)=\operatorname{HC}(\lambda T). 
\]
\end{theorem}

In particular, the unimodular sequence $(\lambda^n)_n$ preserves hypercyclicity.
Motivated by this result, in \cite{BC14}, Bayart and Costakis asked for which sequences $(\lambda_n)_n\in\mathbb T^{\mathbb N_0}$ the equivalence
\[
    x\in\operatorname{HC}(T)
    \quad\Longleftrightarrow\quad
    \overline{\{\lambda_nT^nx\colon n\in\mathbb N_0\}}=X
\]
holds for every complex topological vector space $X$, every operator $T\colon X\to X$ and every vector $x\in X$.
They gave an affirmative answer for unimodular sequences with polynomial phases.

\begin{theorem}[{\cite[Theorem~1.1]{BC14}}]\label{thm:polynomial-hypercyclic}
Let $T$ be an operator on a complex topological vector space $X$ and let $P$ be a real polynomial.
Then a vector $x\in X$ is hypercyclic for $T$ if and only if
\[
    \overline{\{e^{iP(n)}T^nx\colon n\in\mathbb N_0\}}=X. 
\]
\end{theorem}

Bayart and Costakis also established the corresponding result for frequently hypercyclic vectors \cite[Theorem~1.2]{BC14}.
On the other hand, they showed that arbitrary unimodular sequences need not preserve hypercyclicity, even when the weights take only finitely many values.
Thus, the preservation of hypercyclicity depends not only on the moduli of the weights but also on their arrangement along the orbit.
Recently, hypercyclicity of the weighted orbits $(\lambda_nT^nx)_n$ on complex F-spaces has been investigated in~\cite{LRY26}.

In this paper, we investigate the corresponding problem for recurrent vectors.
For a vector $x\in X$ and a subset $U$ of $X$, denote
\[
    N_T(x,U):=\{n\in\mathbb N_0\colon T^nx\in U\}.
\]
The vector $x$ is called a \emph{recurrent vector} of $T$ if $N_T(x,U)$ is infinite for every neighborhood $U$ of $x$.
Denote the set of recurrent vectors by $\Rec(T)$.
In \cite{CMP14}, Costakis, Manoussos and Parissis established an analogue of the rotation result of Le\'on and M\"uller for recurrent vectors of operators on complex Banach spaces.
Their proof extends to complex topological vector spaces without essential changes.

\begin{theorem}[{\cite[Proposition~2.3]{CMP14}}]\label{thm:LM-recurrence}
Let $T$ be an operator on a complex topological vector space $X$. 
Then for every $\lambda\in\mathbb T$, one has
\[
    \Rec(T)=\Rec(\lambda T).
\]
\end{theorem}

The rotation invariance extends to more general notions of recurrence defined by Furstenberg families.
Let $\cf$ be a \emph{(Furstenberg) family} (i.e., an upward hereditary nonempty collection of nonempty subsets of $\mathbb N_0$).
A vector $x\in X$ is called an \emph{$\cf$-recurrent vector} of $T$ if $N_T(x,U)\in\cf$ for every neighborhood $U$ of $x$.
Denote the set of $\cf$-recurrent vectors by $\RecF(T)$.
We refer the reader to \cite{BGLP22,CM22a,CM22b,CM25} and \cite{CP12} for further studies of recurrence and $\cf$-recurrence in linear dynamics. 
In \cite{BGLP22}, Bonilla, Grosse-Erdmann, L\'opez-Mart\'inez and Peris extended the preceding rotation invariance result to families with the CuSP property.

\begin{theorem}[{\cite[Theorem~8.7]{BGLP22}}]\label{thm:bglp22-lambda}
Let $T$ be an operator on a complex topological vector space $X$ and let $\cf$ be a family with the CuSP property.
Then for every $\lambda\in\mathbb T$, one has
\[
    \RecF(T)=\RecF(\lambda T).
\]
\end{theorem}

Let $\bs\lambda=(\lambda_n)_n$ be a complex sequence.
For a vector $x\in X$ and a subset $U$ of $X$, we denote
\[
    N_T^{\bs\lambda}(x,U)
    :=\{n\in\mathbb N_0\colon \lambda_nT^nx\in U\}. 
\]
Put
\[
    \RecF^{\bs\lambda}(T):=\left\{x\in X\colon N_T^{\bs\lambda}(x,U)\in\cf,\ \forall \text{ neighborhood }U\text{ of }x\right\}. 
\]
We simply write $\operatorname{Rec}^{\bs\lambda}(T)$ if $\cf=\cf_{\mathrm{inf}}$, the family of infinite subsets of $\mathbb N_0$. 
The present problem is therefore to replace the special unimodular sequence $(\lambda^n)_n$ by an arbitrary complex sequence $\bs\lambda$ and to determine, for a given family $\cf$, when
\[
    \RecF(T)=\RecF^{\bs\lambda}(T)
\]
holds for every complex topological vector space $X$ and every operator $T\colon X\to X$.

It is natural to separate the two inclusions:
$\RecF^{\bs\lambda}(T)\subset\RecF(T)$ and
$\RecF(T)\subset\RecF^{\bs\lambda}(T)$.
The first is a \emph{removal} problem, whereas the second is a \emph{preservation} problem.
The two directions turn out to be controlled by different mechanisms.
Our first main result gives a complete characterization for ordinary recurrence.

\begin{maintheorem}\label{thm:main-rec}
Let $\bs\lambda$ be a complex sequence.
Then $\Rec(T)=\Rec^{\bs\lambda}(T)$ holds for every complex topological vector space $X$ and every operator $T\colon X\to X$ if and only if 
\[
    \cf_{\mathrm{ip}}^*\text{-}\displaystyle\lim_n\lambda_n=1\quad\text{and}\quad |\lambda_n|\to1\text{ along the nonzero terms}. 
\]
\end{maintheorem}

To obtain Theorem~\ref{thm:main-rec} and extend it to more families, Section~3 develops separate characterizations for removal and preservation.
For removal, we first characterize the scalar sets $\Gamma$ for which $\Gamma$-super-recurrence coincides with ordinary recurrence.
Building on this characterization, we obtain a necessary and sufficient condition for universal removal in terms of the convergence of the moduli of the nonzero weights along the dual family, under the CuSP property, the Ramsey property, and a suitable separation condition on the family.
For preservation, we first establish a characterization for arbitrary families via recurrent points of the binary shift system $(\{0,1\}^{\mathbb N_0},\sigma)$.
For pairs of families satisfying a suitable dynamical realization condition, we further derive a more explicit and readily verifiable characterization in terms of convergence along the dual family.
The above characterizations for removal and preservation yield Theorem~\ref{thm:main-rec} and the corresponding characterizations for reiteratively, U-frequently and piecewise syndetically recurrent vectors.
Using a direct approach, we also obtain complete characterizations of weighted recurrence for filters, including $\cf_{\mathrm{ip}}^*$ and $\Delta^*$.

Our second main result provides a sufficient condition for $\RecF(T)=\RecF^{\bs\lambda}(T)$ provided $\cf\subset\cf_{\mathrm{inf}}$ has the CuSP property, based on distal weight sequences with initial value $1$.
Let $B\colon\omega\to\omega$ be the backward shift on $\omega=\mathbb C^{\mathbb N_0}$, endowed with the product topology, defined by
\[
    B(x_0,x_1,x_2,\dotsc)=(x_1,x_2,x_3,\dotsc).
\]
Treating a bounded complex sequence $\bs a$ as a vector in $\omega$, we denote
\[
    \Sigma_{\bs a}=\overline{\{B^n\bs a\colon n\in\mathbb N_0\}},
\]
a compact subset of $\omega$.

\begin{maintheorem}\label{thm:main-distal-points}
Let $\bs\lambda$ be a complex sequence.
If there exists a bounded complex sequence $\bs\mu$ which is distal in $(\Sigma_{\bs\mu},B)$ with $\mu_0=1$ and $\bs\lambda-\bs\mu\in c_0$, then for every complex topological vector space $X$, every operator $T\colon X\to X$ and every family $\cf\subset\cf_{\mathrm{inf}}$ with the CuSP property, one has
\[
    \RecF(T)\subset\RecF^{\bs\lambda}(T).
\]
If in addition, $|\lambda_n|\to1$ along the nonzero terms, then
\[
    \RecF^{\bs\lambda}(T)=\RecF(T).
\]
\end{maintheorem}

The preservation assertion follows from a product recurrence argument for compact dynamical systems established in Section~2.
Indeed, distality ensures that the product of the distal sequence $\bs\mu$ with any $\cf$-recurrent point of the binary shift system $(\{0,1\}^{\mathbb N_0},\sigma)$ is again $\cf$-recurrent.
Since the original weight sequence $\bs\lambda$ is asymptotic to the distal sequence $\bs\mu$, the preservation property extends to the original weighting, yielding the desired inclusion.
Moreover, if the moduli of the nonzero weights converge to $1$, the reverse inclusion follows from the $\Gamma$-super-recurrent result established in Section~3, and hence equality holds.

The two main theorems thus reflect different approaches to weighted recurrence.
The first exploits combinatorial properties and dynamical realizations of return-time sets to obtain characterizations for suitable families.
The second uses distal dynamics to establish preservation for every family $\cf\subset\cf_{\mathrm{inf}}$ with the CuSP property, without requiring any dynamical realization condition on the family.

The paper is organized as follows.
Section~2 contains the background on Furstenberg families and topological dynamics, including a product recurrence theorem for compact dynamical systems.
In Section~3, we prove Theorem~\ref{thm:main-rec} and develop the combinatorial approach to removal and preservation, including characterizations for reiterative, U-frequent and piecewise syndetic recurrence.
We also obtain characterizations for filters, including $\cf_{\mathrm{ip}}^*$ and $\Delta^*$, and extend our results to finitely many weight sequences acting coordinatewise on direct sums of operators.
Section~4 is devoted to Theorem~\ref{thm:main-distal-points} and its variations.
In Section~5, we present applications and study the structure of distal weight sequences.

\section{Topological dynamics}
\subsection{\texorpdfstring{Subsets of $\mathbb N_0$}{Subsets of N0}}
Let $\mathbb N$ be the set of positive integers and denote $\mathbb N_0=\mathbb N\cup\{0\}$.
A nonempty collection $\cf$ of nonempty subsets of $\mathbb N_0$ is called a \emph{Furstenberg family} (or \emph{family} for short) if it is hereditary upward: for any $A\subset B\subset\mathbb N_0$ with $A\in\cf$, one has $B\in\cf$. 
The \emph{dual family} of $\cf$ is given by 
\[
    \cf^*=\left\{F\subset\mathbb N_0\colon F\cap A\neq\emptyset,\ \forall A\in\cf\right\}. 
\]
Detailed discussions of Furstenberg families can be found in \cite{F81}.

We recall several standard families. 
Write $\cf_{\mathrm{inf}}$ and $\cf_{\mathrm{cf}}$ for the families of infinite and cofinite subsets of $\mathbb N_0$, respectively, where a set is cofinite if its complement in $\mathbb N_0$ is finite.
A subset of $\mathbb N_0$ is called \emph{syndetic} if it is infinite and has bounded gaps, and \emph{thick} if it contains arbitrarily long intervals.
The corresponding families are denoted by $\cf_{\mathrm s}$ and $\cf_{\mathrm t}$.
We write $\cf_{\mathrm{ps}}$ for the family of \emph{piecewise syndetic} sets, namely, those that can be expressed as intersections of syndetic and thick sets.
Finally, a set $F\subset\mathbb N_0$ is \emph{thickly syndetic} if, for each $L\in\mathbb N_0$, the set
\[
    \{n\in\mathbb N_0\colon \{n,n+1,\dotsc, n+L\}\subset F\}
\]
is syndetic.
The family of such sets is denoted by $\cf_{\mathrm{ts}}$.

For $A\subset\mathbb N_0$, the \emph{lower density} and \emph{upper density} of $A$ are defined as
\[
\underline d(A)=\liminf_{N\to\infty}\frac{|A\cap[0,N)|}{N},\quad\text{ and }\quad \overline d(A)=\limsup_{N\to\infty}\frac{|A\cap[0,N)|}{N}, 
\]
and the \emph{lower Banach density} and \emph{upper Banach density} of $A$ are defined as
\[
\underline{\operatorname{Bd}}(A) =\lim_{N\to\infty}\inf_{m\in\mathbb{N}_0}
\frac{|A\cap[m,m+N)|}{N},\quad\text{ and }\quad \overline{\operatorname{Bd}}(A) =\lim_{N\to\infty}\sup_{m\in\mathbb{N}_0}
\frac{|A\cap[m,m+N)|}{N}.
\]
We denote the families of sets with positive lower density, positive upper density, and positive upper Banach density by $\cf_{\mathrm{pld}}$, $\cf_{\mathrm{pud}}$, and $\cf_{\mathrm{pubd}}$, respectively.
The families of sets with lower density one and lower Banach density one are denoted by $\cf_{\mathrm{ld1}}$ and $\cf_{\mathrm{lbd1}}$, respectively.
It is known that $\cf_{\mathrm{inf}}^*=\cf_{\mathrm{cf}}$, $\cf_{\mathrm{pubd}}^*=\cf_{\mathrm{lbd1}}$, $\cf_{\mathrm{pud}}^*=\cf_{\mathrm{ld1}}$ and $\cf_{\mathrm{ps}}^*=\cf_{\mathrm{ts}}$. 

A family $\cf$ is called a \emph{filter} if $A\cap B\in\cf$ whenever $A,B\in\cf$. 
We say that a family $\cf$ has the \emph{Ramsey property} if for any $A_1,A_2,\dotsc,A_q\subset\mathbb N_0$ with $A_1\cup A_2\cup\dotsb \cup A_q\in\cf$, one has $A_j\in\cf$ for some $j\in\{1,2,\dotsc, q\}$, or equivalently, we have $F_1\cap F_2\in\cf$ whenever $F_1\in\cf$ and $F_2\in\cf^*$. 
It can be seen that a family $\cf$ has the Ramsey property if and only if $\cf^*$ is a filter. 
The families $\cf_{\mathrm{inf}}$, $\cf_{\mathrm{pubd}}$ and $\cf_{\mathrm{pud}}$ have the Ramsey property.
The same holds for $\cf_{\mathrm{ps}}$ (see \cite[Theorem~1.24]{F81}).

For a sequence $(n_k)_k$ of positive integers, define
\[
    \operatorname{FS}(n_k)_k
    =
    \biggl\{
        \sum_{k\in F}n_k\colon 
        F\subset\mathbb N_0
        \text{ is finite and nonempty}
    \biggr\}.
\]
A set $A\subset\mathbb N_0$ is called an \emph{IP-set} if $\operatorname{FS}(n_k)_k\subset A$ for some sequence $(n_k)_k$ of positive integers.
The family of all IP-sets is denoted by $\cf_{\mathrm{ip}}$.

A set $A\subset\mathbb N_0$ is called a \emph{$\Delta$-set} if there exists an infinite set $F\subset\mathbb N_0$ such that
\[
    (F-F)\cap\mathbb N_0\subset A,
\]
where $F-F=\{m-n\colon m,n\in F,\ m\neq n\}$. 
The family of all $\Delta$-sets is denoted by $\Delta$.
The families $\cf_{\mathrm{ip}}$ and $\Delta$ have the Ramsey property, see \cite[Theorem 3.1]{H74} and \cite[Proposition 9.6]{F81}, respectively.
Following \cite{BGLP22}, we recall the notion of the CuSP property.
A family $\cf$ has the \emph{cut--shift--and--paste property} (or \emph{CuSP property} for short) if for every finite cover $\mathbb N_0=I_1\cup\cdots\cup I_q$, every $r_1,\dotsc,r_q\in\mathbb N_0$, and every $ A\in\cf$,
\[
   \bigcup_{j=1}^q\bigl(r_j+(A\cap I_j)\bigr)\in\cf.
\]
The families $\cf_{\mathrm{inf}},\cf_{\mathrm{pubd}},\cf_{\mathrm{pud}},\cf_{\mathrm s}$ and $\cf_{\mathrm{pld}}$ have this property \cite[Lemma~4.1]{BGLP22}.
This also holds for $\cf_{\mathrm{ps}}$, as it is shift-invariant with the Ramsey property. 
We shall also use its equivalent formulation for a finite cover $A=A_1\cup\cdots\cup A_q$ of a member $A\in\cf$:
\[
\bigcup_{j=1}^q(r_j+A_j)\in\cf.
\]
Recall that a family $\cf$ is full if $A\setminus F\in\cf$ whenever $A\in\cf$ and $F\subset\mathbb N_0$ is finite.
It is easy to check that every family $\cf\subset\cf_{\mathrm{inf}}$ with the CuSP property is full.
\subsection{Topological dynamics}
A \emph{(topological) dynamical system} is a pair $(X,T)$, where $X$ is a Hausdorff space and $T\colon X\to X$ is continuous. 
Throughout this paper, we mainly consider two types of dynamical systems: compact dynamical systems, where $X$ is compact and metrizable, and linear dynamical systems, where $X$ is a complex topological vector space and $T\colon X\to X$ is continuous and linear.
We shall call the latter maps \emph{operators}. 

A point $x\in X$ is said to be \emph{recurrent} if $N_T(x,U):=\{n\in\mathbb N_0\colon T^nx\in U\}$ is infinite for every neighborhood $U$ of $x$. 
The set of recurrent points is denoted by $\Rec(T)$. 
Let $\cf$ be a family. 
A point $x\in X$ is said to be \emph{$\cf$-recurrent} if $N_T(x,U)\in\cf$ for every neighborhood $U$ of $x$. 
The set of $\cf$-recurrent points is denoted by $\RecF(T)$. 
When $T$ is an operator, the elements of $\Rec(T)$ and $\RecF(T)$ are called \emph{recurrent vectors} and \emph{$\cf$-recurrent vectors}, respectively.
For further studies of recurrence and $\cf$-recurrence in linear dynamics, we refer the reader to \cite{CMP14,BGLP22,GLM23}.

In compact dynamics, for certain families, return-time sets of recurrent points admit useful combinatorial characterizations.
For a family $\cf$, let $\mathcal E(\cf)$ denote the family of sets $A\subset\mathbb N_0$ for which there exists a decreasing sequence $(A_k)_k$ of subsets of $A$ such that $A_k\in\cf$ and
\[
    \forall n\in A_k,\ \exists l\in\mathbb N_0\text{ with }
    n+A_l\subset A_k
\]
for every $k\in\mathbb N_0$.
It is known that $\mathcal E(\cf_{\mathrm{inf}})=\cf_{\mathrm{ip}}$. 
A member of $\cf_{\mathrm D}:=\mathcal E(\cf_{\mathrm{pubd}})$ is called a \emph{$D$-set}, while a member of $\cf_{\mathrm{qc}}:=\mathcal E(\cf_{\mathrm{ps}})$ is called a \emph{quasi-central set}. 
These three families, as well as $\mathcal E(\cf_{\mathrm{pud}})$, have the Ramsey property, see \cite[Corollary~3.8 and Remark~3.10]{LL23}. 
See also \cite{L12,LLY26} for further discussion on essential $\cf$-sets.
A set $A\subset\mathbb N_0$ is called \emph{dynamically central syndetic} if there exists $C\subset A\cup\{0\}$ with $0\in C$ such that $\{n\in\mathbb N_0\colon n+K\subset C\}\in\cf_{\mathrm s}$ for every finite subset $K\subset C$.
That is, every finite subset of $C$ has syndetically many translates contained in $C$.
The family of all dynamically central syndetic sets is denoted by $\cf_{\mathrm{dcs}}$.

The following theorem summarizes the characterizations of return-time sets of recurrent, $\cf_{\mathrm{pubd}}$-recurrent, $\cf_{\mathrm{pud}}$-recurrent, piecewise syndetically recurrent and uniformly recurrent points in compact dynamical systems.

\begin{theorem}\label{thm:realization}
Let $A\subset\mathbb N_0$.
For each of the following pairs $(\cf_0,\cf)$, one has $A\in\cf_0$ if and only if there exist a compact dynamical system $(Y,S)$, a point $y\in\Rec_{\cf}(S)$ and a neighborhood $V$ of $y$ such that $N_S(y,V)\subset A\cup\{0\}$. 
\begin{enumerate}
    \item $(\cf_{\mathrm{ip}},\cf_{\mathrm{inf}})$ \cite[Theorem~2.17]{F81};

    \item $(\cf_{\mathrm D},\cf_{\mathrm{pubd}})$ \cite[Theorem~5.7 and Example~5.10]{LLY26};

    \item $(\mathcal E(\cf_{\mathrm{pud}}),\cf_{\mathrm{pud}})$ \cite[Theorem~5.7 and Example~5.10]{LLY26};

    \item $(\cf_{\mathrm{qc}},\cf_{\mathrm{ps}})$ \cite[Theorem~1.2]{LLY26};

    \item $(\cf_{\mathrm{dcs}},\cf_{\mathrm s})$ \cite[Theorem~B]{GL25}.
\end{enumerate}
\end{theorem}
For assertion (5), a group-action version of the characterization of dynamically central syndetic sets was recently established in~\cite{LY26}.
For a dynamical system $(X,T)$ and a point $x\in X$, the \emph{orbit} of $x$ is given by 
\[
    \Orb(x,T)=\{T^nx\colon n\in\mathbb N_0\}. 
\]

Let $(X,T)$ be a compact dynamical system with a compatible metric $d$. 
A pair $(x,z)\in X\times X$ is said to be 
\begin{itemize}
    \item \emph{proximal} if $\liminf_{n}d(T^nx,T^nz)=0$; 
    \item \emph{asymptotic} if $\lim_{n}d(T^nx,T^nz)=0$. 
\end{itemize}
A point $x\in X$ is called \emph{distal} if it is not proximal to any distinct point in $\overline{\Orb(x,T)}$. 
Since $X$ is compact, these two notions are independent of the choice of compatible metrics. 
A point $x\in X$ is called \emph{product recurrent} if, for every recurrent point $y$ in any compact dynamical system $(Y,S)$, the pair $(x,y)$ is recurrent in the product system $(X\times Y,T\times S)$. 
The following result connects distality, product recurrence with $\cf^*_{\mathrm{ip}}$-recurrence. 
\begin{theorem}[{\cite[Theorem~9.11]{F81}}]\label{thm:product-rec}
Let $(X,T)$ be a compact dynamical system and let $x\in X$.
Then the following assertions are equivalent.
\begin{enumerate}
    \item $x$ is distal;
    \item $x$ is product recurrent;
    \item $x$ is $\cf_{\mathrm{ip}}^*$-recurrent. 
\end{enumerate}
\end{theorem}
In \cite[Theorem~1.7]{LLY26}, product recurrence of distal points was extended to families satisfying certain algebraic and combinatorial conditions in the setting of group actions. 
We establish an analogous result for families with the CuSP property.
To do this, we recall that the enveloping semigroup $E(X,T)$ of a compact dynamical system $(X,T)$ is the closure of $\{T^n\colon n\in\mathbb N_0\}$ in $X^X$, endowed with the topology of pointwise convergence.
It is a compact right-topological semigroup under composition.
See \cite{F81} for more details of enveloping semigroup. 
We also recall the Ellis--Numakura lemma (see \cite[Lemma 8.4]{F81}), which asserts that every non-empty compact right-topological semigroup contains an idempotent.
Moreover, if $y$ is distal, then every idempotent $u\in E(Y,S)$ satisfies $uy=y$.

\begin{theorem}\label{thm:distal-points}
Let $\cf$ be a family with the CuSP property and let $(X,T)$ and $(Y,S)$ be two compact dynamical systems. 
If $y\in Y$ is distal, then for every $x\in\RecF(T)$, we have $(x,y)\in\RecF(T\times S)$. 
\end{theorem}

\begin{proof}
Fix $x\in\RecF(T)$. 
Fix neighborhoods $U$ of $x$ and $V$ of $y$. 
Let $Z=\cl{\Orb((x,y),T\times S)}$. 
Then $K=\{z\in Y\colon (x,z)\in Z\}$ is non-empty and compact.

\medskip 
\noindent \textbf{Claim}: For every $z\in K$, we have $(x,y)\in\cl{\Orb((x,z),T\times S)}$. 
\begin{proof}[Proof of the Claim]
Let $E=E(X\times Y,T\times S)$ be the enveloping semigroup, that is, the closure of $\{(T\times S)^n\colon n\in\mathbb N_0\}$ in $(X\times Y)^{X\times Y}$ with the topology of pointwise convergence.
Every $r\in E$ has coordinate factors $r_X\in E(X,T)$ and $r_Y\in E(Y,S)$. 
Since $(x,z)\in Z$, choose $p\in E$ with $p(x,y)=(x,z)$; in particular $p_Xx=x$. 
Put $L=\{r\in E\colon r_Xx=x\}$.
Then $L$ is a non-empty compact subsemigroup, $p\in L$, and $Lp$ is a non-empty compact left ideal of $L$. 
By the Ellis--Numakura lemma, $Lp$ contains an idempotent $u=vp$ with $v\in L$. 
Its $Y$-coordinate $u_Y$ is an idempotent of $E(Y,S)$, and distality of $y$ gives $u_Yy=y$.
Consequently $v_Xx=x$ and $v_Yz=v_Yp_Yy=u_Yy=y$. 
Thus $v(x,z)=(x,y)$, proving the claim.
\end{proof}

For each $z\in K$, choose $r_z\in\mathbb N_0$ such that $T^{r_z}x\in U$ and $S^{r_z}z\in V$, and neighborhoods $O_z$ of $x$, $W_z$ of $z$ with $T^{r_z}O_z\subset U$ and $S^{r_z}W_z\subset V$.
By the compactness of $K$, choose $z_1,\dotsc,z_q$ with $K\subset W_{z_1}\cup\cdots\cup W_{z_q}$. 
Let
\[
O=\bigcap_{j=1}^q O_{z_j},\quad
W=\bigcup_{j=1}^q W_{z_j}.
\]
Since $C:=Z\cap\bigl(X\times(Y\setminus W)\bigr)$ is compact and $x\notin\pi_X(C)$, there exists a neighborhood $O_0\subset O$ of $x$ disjoint from $\pi_X(C)$. 
Thus $N_T(x,O_0)\subset N_S(y,W)$. 
Put $A=N_T(x,O_0)\in\cf$ and $A_j=N_S(y,W_{z_j})\cap A$ for $1\leq j\leq  q$.
Then $A=A_1\cup\cdots\cup A_q$.
For every $n\in A_j$, we have $(T^{n+r_{z_j}}x,S^{n+r_{z_j}}y)\in U\times V$.
Hence
\[
\bigcup_{j=1}^q (r_{z_j}+A_j)
\subset N_{T\times S}((x,y),U\times V).
\]
The CuSP property of $\cf$ and the fact $A\in\cf$ complete the proof.
\end{proof}

\subsection{Weighted recurrence of operators}
Let $\bs\lambda$ be a complex sequence, let $X$ be a complex topological vector space and let $T\colon X\to X$ be an operator. 
For $x\in X$ and $U\subset X$, we denote 
\[
    N_T^{\bs\lambda}(x,U):=\{n\in\mathbb N_0\colon \lambda_nT^nx\in U\}. 
\]
Let $\cf$ be a family. 
We denote 
\[
    \RecF^{\bs\lambda}(T):=\left\{x\in X\colon N_T^{\bs\lambda}(x,U)\in\cf,\ \forall \text{ neighborhood }U\text{ of }x\right\}. 
\]
For the family $\cf_{\mathrm{inf}}$, we simply write $\Rec^{\bs\lambda}(T)$. 
We next investigate the relationship between weighted $\cf$-recurrent vectors associated with weight sequences under perturbations.
\begin{proposition}\label{prop:tendstoone}
Let $T$ be an operator on a complex topological vector space $X$ and let $\cf$ be a full family. 
    Let $\bs\lambda$ and $\bs\mu$ be two sequences such that $\lambda_n/\mu_n\to 1$ as $n\to\infty$ for $\mu_n\neq 0$. 
    Then 
    \[
        \RecF^{\bs\mu}(T)\subset \RecF^{\bs\lambda}(T). 
    \]
\end{proposition}

\begin{proof}
Let $x\in \RecF^{\bs\mu}(T)$ and let $U$ be a neighborhood of $x$. 
We may assume that $x\neq 0$. 
Let $D$ be a neighborhood of $1$ and $V$ be a neighborhood of $x$ with $0\notin V$ and $D\cdot V\subset U$. 
Let $N\in\mathbb N_0$ be such that $\lambda_n/\mu_n\in D$ for $n>N$ with $\mu_n\neq 0$. 
Let $A=N_T^{\bs\mu}(x,V)\cap [N+1,\infty)\in\cf$. 
For every $n\in A$, we have $\mu_n\neq 0$ and 
\[
    \lambda_nT^nx=(\lambda_n/\mu_n)\mu_nT^nx\in D\cdot V\subset U. 
\]
That is, $x\in\RecF^{\bs\lambda}(T)$. 
\end{proof}

The following consequences follow immediately from Proposition~\ref{prop:tendstoone}.

\begin{corollary}
Let $T$ be an operator on a complex topological vector space $X$ and let $\cf$ be a full family. 
Then the following assertions hold.
\begin{enumerate}
    \item If $\bs\lambda$ and $\bs\mu$ are two complex sequences such that $\bs\mu$ is eventually nonzero and $\lambda_n/\mu_n\to1$ as $n\to\infty$, then
    \[
        \RecF^{\bs\lambda}(T)=\RecF^{\bs\mu}(T); 
    \]
    \item For every complex sequence $\bs\lambda$ and every $\bs\nu\in c_{00}$, one has
    \[
        \RecF^{\bs\lambda}(T)=\RecF^{\bs\lambda+\bs\nu}(T); 
    \]
    
\item For every $\bs\lambda\in\mathbb T^{\mathbb N_0}$ and every $\bs\mu\in c_0$, one has
\[
    \RecF^{\bs\lambda}(T)=\RecF^{\bs\lambda+\bs\mu}(T).
\]
\end{enumerate}
\end{corollary}

\section{Combinatorial Characterizations of Weighted Recurrence}

In this section, we characterize the universal removal and preservation of weighted $\cf$-recurrence for families satisfying suitable combinatorial conditions.
We then apply these characterizations to several families.
We conclude with results for filters and for finitely many weight sequences acting coordinatewise on direct sums of operators.

\subsection{Scalar removal and super-recurrence}
We investigate complex sequences for which weighted recurrence implies ordinary recurrence.
Let $\omega=\mathbb C^{\mathbb N_0}$ be endowed with the product topology, and let $B\colon\omega\to\omega$ be the backward shift defined by
\[
B(x_0,x_1,x_2,\dotsc)=(x_1,x_2,x_3,\dotsc).
\]
We first show, by considering $B$, that the moduli of the nonzero terms of such sequences must converge to $1$.
We then establish a recurrence analogue of the result for $\mathbb T$-supercyclicity due to Le\'on and M\"uller and characterize the sets $\Gamma\subset\mathbb C$ for which $\Gamma$-super-recurrence is equivalent to ordinary recurrence.

\begin{lemma}\label{lem:sequence-remove}
    Let $\bs\lambda$ be a complex sequence. 
    If $\Rec^{\bs\lambda}(T)\subset\Rec(T)$ for every complex topological vector space $X$ and every operator $T\colon X\to X$, then $|\lambda_n|\to 1$ along the nonzero terms. 
\end{lemma}

\begin{proof}
Assume the conclusion fails.
Then there exist $\rho>1$, $h\in\{-1,1\}$, and an infinite set $E\subset\mathbb N_0$ such that $|\lambda_n|^h\geq \rho$ for every $n\in E$. 
Choose an increasing sequence $(q_k)_k$ in $E$ satisfying
\[
q_{k+1}>q_0+\cdots+q_k,\quad q_0\geq 1.
\]
Let $B$ be the backward shift on $\omega$.
For a finite set $F\subset\mathbb N_0$ put
\[
Q_F=\sum_{j\in F}q_j,\quad (Q_{\emptyset}=0).
\]
The map $F\mapsto Q_F$ is injective.
Define $x\in\omega$ by
\[
x_m=
\begin{cases}
\displaystyle\prod_{j\in F}\lambda_{q_j}^{-1},
& m=Q_F\text{ for some finite }F,\\
0,&\text{otherwise}.
\end{cases}
\]
Then $x_0=1$. 
Fix $m\in\mathbb N_0$. 
If $m=Q_F$ for some finite $F$, we have $\lambda_{q_k}x_{m+q_k}=x_m$ provided $k\notin F$. 
If $m$ is not a finite subsum, choose $k$ so large that $q_k>m$ and $q_{k+1}>q_k+m$.
Any representation of $m+q_k$ as a finite subsum can use no $q_j$ with $j>k$, by the second inequality.
It must use $q_k$, because the sum of all $q_j$ with $j<k$ is strictly smaller than $q_k$.
Removing $q_k$ would then represent $m$ as a finite subsum, a contradiction.
Hence $m+q_k$ is not a finite subsum and again $\lambda_{q_k}x_{m+q_k}=x_m=0$.
Since $m$ is arbitrary, we have 
\[
\lambda_{q_k}B^{q_k}x\longrightarrow x, 
\]
giving $x\in\operatorname{Rec}^{\bs\lambda}(B)$. 

If $n>0$ is not of the form $Q_F$, then $x_n=0$.
Otherwise, $n=Q_F$ for some nonempty finite set $F$, and
\[
|x_n|^h
=\prod_{j\in F}|\lambda_{q_j}|^{-h}
\leq  \rho^{-|F|}
\leq  \rho^{-1}.
\]
Consequently, for every $n>0$, $|x_n-1|\geq \min\{1-\rho^{-1},\,\rho-1\}>0$. 
Hence the zeroth coordinate of $B^nx-x$ is uniformly separated from $0$ for all $n>0$, so $x$ is not recurrent.
This is impossible.
\end{proof}
In \cite{AB22}, Mohamed Amouch and Otmane Benchiheb studied the notion of super-recurrence on complex Banach spaces. 
Let $T$ be an operator on a complex topological vector space $X$ and let $\cf$ be a family. 
Let $\Gamma$ be a subset of $\mathbb C$. 
For $x\in X$ and $U\subset X$, we denote 
\[
    N_T(\Gamma x,U)=\left\{n\in\mathbb N_0\colon \exists\gamma\in\Gamma\text{ with }\gamma T^nx\in U\right\}, 
\]
\[
    \operatorname{SRec}^{\Gamma}_{\cf}(T):=\left\{x\in X\colon N_T(\Gamma x,U)\in\cf,\ \forall\text{ neighborhood }U\text{ of }x\right\} \text{ and }
\]
\[
    \operatorname{SC}^{\Gamma}_{\cf}(T):=\left\{x\in X\colon N_T(\Gamma x,U)\in\cf,\ \forall\text{ nonempty open }U\subset X\right\}. 
\]
For $\cf=\cf_{\mathrm{inf}}$, we suppress the notation $\cf$ and write $\operatorname{SRec}^{\Gamma}(T)$ and $\operatorname{SC}^{\Gamma}(T)$ for short. 
The vectors in $\operatorname{SRec}^{\mathbb C}(T)$ are said to be \emph{super-recurrent}. 
The above definition is topological, which does not require any metric. 
On complex Banach spaces, the above notion of super-recurrence coincides with that in \cite{AB22}. 
It is observed that 
\[
\RecF^{\bs\lambda}(T)\subset\operatorname{SRec}_{\cf}^{\{\lambda_n\colon n\in\mathbb N_0\}}(T)    
\]
for every complex sequence $\bs\lambda$. 
In \cite[Corollary 2]{LM04}, Le\'on and M\"uller showed that $\operatorname{SC}^{\mathbb T}(T)=\operatorname{HC}(T)$ for every operator $T$ on complex Banach spaces. 
In \cite[Theorem A]{CEM16}, Charpentier, Ernst and Menet showed that a nonempty set $\Gamma$ satisfies $\operatorname{SC}^{\Gamma}(T)=\operatorname{HC}(T)$ for every operator $T$ on complex Banach spaces if and only if $\Gamma\setminus\{0\}$ is nonempty, bounded and bounded away from zero. 
Next we formulate the analogues of these two results for $\mathbb T$-super-recurrence and $\Gamma$-super-recurrence on complex topological vector spaces. 
\begin{lemma}\label{lem:T-super-rec}
Let $T$ be an operator on a complex topological vector space $X$ and let $\cf$ be a family with the CuSP property. 
Then  
\[
    \operatorname{SRec}^{\mathbb T}_{\cf}(T)=\RecF(T). 
\]
\end{lemma}

\begin{proof}
The inclusion $\RecF(T)\subset \operatorname{SRec}^{\mathbb T}_{\cf}(T)$ is immediate since $1\in\mathbb T$. 
It remains to show $\operatorname{SRec}^{\mathbb T}_{\cf}(T)\subset \RecF(T)$. 
To see this, fix $x\in\operatorname{SRec}^{\mathbb T}_{\cf}(T)$. 
For every neighborhood $W$ of $x$, set
\[
K_W=\cl{\{\lambda\in\mathbb T\colon \lambda T^nx\in W\text{ for some }n\in\mathbb N_0\}}\subset\mathbb T.
\]
Since $\mathbb T$ is compact, the set 
\[
K:=\bigcap_{W\ni x}K_W
\]
is a non-empty compact subset of $\mathbb T$.

\textbf{Claim}: For every $\mu\in K$ and every neighborhood $V$
of $x$, there exists $r\in\mathbb N_0$ such that
\[
T^rx\in\mu V.
\]
\begin{proof}[Proof of the claim]
Fix a neighborhood $O$ of $\mu^{-1}x$. 
By continuity of scalar multiplication and inversion on $\mathbb T$, choose a neighborhood $W$ of $x$ and a neighborhood $D$ of $\mu$ in $\mathbb T$ such that
\[
\lambda^{-1}W\subset O\quad(\lambda\in D).
\]
Put $C=\overline{\operatorname{Orb}(x,T)}$.
Since $\mu\in K_W$, there exists $n\in\mathbb N_0$ and $\lambda\in D\cap \mathbb T$ with $\lambda T^nx\in W$, hence $T^nx\in O$.
Then $\mu^{-1}x\in C$. 

Since $\mu^{-1}x\in C$ and $C$ is $T$-invariant, for every $m\in\mathbb N_0$, 
\[
\mu^{-1}T^mx=T^m(\mu^{-1}x)\in C. 
\]
This gives that $\mu^{-1}C\subset C$. 
Iterating this inclusion gives $\mu^{-q}x\in C$ for every $q\in\mathbb N$. 
Choose integers $q_j\to\infty$ with $\mu^{-q_j}\to1$.
Then there exists $j\in\mathbb N_0$ with $\mu^{-q_j}x\in V$, which gives that $\mu^{-q_j+1}x\in\mu V$.
Since $\mu^{-q_j+1}x\in\cl{\Orb(x,T)}$, there exists $r\in\mathbb N_0$ with $T^rx\in \mu V$.     
\end{proof}

Now fix a neighborhood $U$ of $x$. 
Choose a neighborhood $V$ of $x$ and $\varepsilon>0$ with $B(1,\varepsilon)\cdot V\subset U$. 
Cover $K$ by finitely many arcs $B(\mu_j,\varepsilon)\cap\mathbb T$, $1\leq  j\leq  q$. 
By the claim choose $r_j$ with
\[
T^{r_j}x\in\mu_jV.
\]
Choose a neighborhood $W_1$ of $x$ such that
\[
T^{r_j}W_1\subset\mu_jV\quad(1\leq  j\leq  q).
\]
There is also a neighborhood $W_2$ of $x$ such that
\[
K_{W_2}\subset\bigcup_{j=1}^qB(\mu_j,\varepsilon).
\]
Otherwise the compact sets
\[
K_W\cap\biggl(\mathbb T\setminus\bigcup_{j=1}^qB(\mu_j,\varepsilon)\biggr)
\]
would have the finite-intersection property, contradicting the definition of $K$.

Put $W=W_1\cap W_2$ and
\[
A=N_T(\mathbb T x,W)\in\cf. 
\]
For every $n\in A$, there exists $\lambda_n\in\mathbb T$ with $\lambda_nT^nx\in W$. 
For $1\leq  j\leq  q$, let
\[
A_j=\{n\in A\colon \lambda_n\in B(\mu_j,\varepsilon)\}.
\]

If $n\in A_j$, then $|\lambda_n^{-1}\mu_j-1|<\varepsilon$ and
\[
T^{n+r_j}x
=\lambda_n^{-1}T^{r_j}(\lambda_nT^nx)
\in\lambda_n^{-1}\mu_jV\subset U.
\]
Thus
\[
\bigcup_{j=1}^q\bigl(r_j+A_j\bigr)\subset N_T(x,U).
\]
The CuSP property gives $N_T(x,U)\in\cf$. 
Hence $x\in\RecF(T)$. 
\end{proof}
In fact, besides $\mathbb T$, there are other subsets $\Gamma$ of $\mathbb C$ such that the $\Gamma$-super-recurrence is equivalent to recurrence. 
Next we give a complete characterization of such $\Gamma$. 
\begin{theorem}
    Let $\Gamma$ be a subset of $\mathbb C$. 
    Then $\operatorname{SRec}^{\Gamma}(T)=\Rec(T)$ holds for every complex topological vector space $X$ and every operator $T\colon X\to X$ if and only if 
    \[
        \Gamma\setminus\{0\}\subset\mathbb T\quad\text{and}\quad 1\in\overline{\Gamma}. 
    \]
    Moreover, under the above equivalent conditions, one has $\operatorname{SRec}^{\Gamma}_{\cf}(T)=\RecF(T)$ for every complex topological vector space $X$, every operator $T\colon X\to X$ and every family $\cf$ with the CuSP property. 
\end{theorem}

\begin{proof}
Assume that $\operatorname{SRec}^{\Gamma}(T)=\Rec(T)$ holds for every complex topological vector space $X$ and every operator $T\colon X\to X$. 
Let $\gamma\in\Gamma\setminus\{0\}$. 
    Consider the constant sequence $\bs\gamma=(\gamma)_n$. 
    It is clear that for every complex topological vector space $X$ and every operator $T\colon X\to X$, we have 
    \[
        \Rec^{\bs\gamma}(T)\subset \operatorname{SRec}^{\Gamma}(T)=\Rec(T). 
    \]
    By Lemma~\ref{lem:sequence-remove}, we have $|\gamma|=1$. 
    Consider the identity operator $I\colon \mathbb C\to\mathbb C$, and $1\in\mathbb C$. 
    Since $1\in\operatorname{SRec}^\Gamma(I)$, for every neighborhood $D$ of $1$, there exist $\gamma\in\Gamma$ and $n\in\mathbb N_0$ with $\gamma I^n1=\gamma\in D$. 
    This gives that $1\in\overline{\Gamma}$.

Assume that $\Gamma\setminus\{0\}\subset\mathbb T$ and $1\in\overline{\Gamma}$ and let $T$ be an operator on a complex topological vector space $X$. 
Fix a family $\cf$ with the CuSP property. 
It remains to show that $\operatorname{SRec}^{\Gamma}_{\cf}(T)=\RecF(T)$. 
Let $x\in\RecF(T)$ and let $U$ be a neighborhood of $x$. 
    Let $D$ be a neighborhood of $1$ and $V$ be a neighborhood of $x$ with $D\cdot V\subset U$. 
    Since $1\in\overline{\Gamma}$, there exists $\gamma\in\Gamma\cap D$, which gives that $\gamma V\subset U$. 
    Let $A=N_T(x,V)\in\cf$. 
    For every $n\in A$, we have $T^nx\in V$ and then $\gamma T^nx\in \gamma V\subset U$. 
    So $A\subset N_T(\Gamma x,U)\in\cf$, giving that $x\in\operatorname{SRec}^{\Gamma}_{\cf}(T)$. 

    Let $x\in\operatorname{SRec}^{\Gamma}_{\cf}(T)$. 
    We shall show that $x\in\RecF(T)$. 
    We may assume that $x\neq 0$, otherwise the result is trivial. 
    Let $U$ be a neighborhood of $x$ with $0\notin U$. 
    By the hypothesis, the set $A=N_T(\Gamma x,U)\in\cf$. 
    Since $0\notin U$, we have 
    \[
        A\subset N_T(\Gamma\setminus\{0\} x,U)\subset  N_T(\mathbb T x,U)\in \cf. 
    \]
    So $x\in\operatorname{SRec}^{\mathbb T}_{\cf}(T)$. 
    By Lemma~\ref{lem:T-super-rec}, we have $x\in\RecF(T)$. 
\end{proof}
Let $\cf$ be a family, and let $(a_n)_n$ be a sequence of complex numbers.
\begin{itemize}
    \item We say that $a\in\mathbb C$ is an \emph{$\cf$-limit} of $(a_n)_n$ if $\{n\in\mathbb N_0\colon a_n\in D\}\in\cf$ for every neighborhood $D$ of $a$. 
    In this case, we write 
    \[
        \cf\text{-}\displaystyle\lim_n a_n=a; 
    \]
    \item If $\{n\in\mathbb N_0\colon a_n\in D\cup\{0\}\}\in\cf$ for every neighborhood $D$ of $a$, then we write 
    \[
        \cf\text{-}\displaystyle\lim_{a_n\neq 0}a_n=a. 
    \]
\end{itemize}

We next characterize the weight sequences admitting universal removal of $\cf$-recurrence for families satisfying certain combinatorial conditions.

\begin{theorem}\label{thm:Ramsey-removal}
    Let $\cf$ be a family with the CuSP property, the Ramsey property and for every $E\in\cf$, there exists a sequence $(F_k)_k$ of $\cf$ such that 
\begin{enumerate}
    \item[(a)] $F_k\subset E$ for every $k$ and $F_{k}\cap F_{l}=\emptyset$ for $k\neq l$;
    \item[(b)] $|m-n|>\max\{k,l\}$ for $m\in F_k$ and $n\in F_l$ with $m\neq n$.
\end{enumerate}
    Let $\bs\lambda$ be a complex sequence.
    Then $\Rec^{\bs\lambda}_{\cf}(T)\subset \Rec_{\cf}(T)$ for every complex topological vector space $X$ and every operator $T\colon X\to X$ if and only if 
    \[
        \cf^*\text{-}\displaystyle\lim_{\lambda_n\neq 0}|\lambda_n|=1. 
    \]
\end{theorem}

\begin{proof}
Assume that $\cf^*\text{-}\displaystyle\lim_{\lambda_n\neq 0}|\lambda_n|=1$. 
    Consider the sequence $\bs\mu=(\mu_n)_n$ defined by
\[
\mu_n=
\begin{cases}
\lambda_n/|\lambda_n|,&\lambda_n\neq 0,\\
1,&\lambda_n=0.
\end{cases}
\]
    Fix $x\in\Rec^{\bs\lambda}_{\cf}(T)$ and let $U$ be a neighborhood of $x$.
    We may assume that $x\neq 0$.
    Choose a neighborhood $D$ of $1$ and a neighborhood $V$ of $x$ such that $0\notin V$ and $D^{-1}\cdot V\subset U$.
    Set
    \[
        A=\{n\in\mathbb N_0\colon |\lambda_n|\in D\text{ or }\lambda_n=0\}.
    \]
    By assumption, $A\in\cf^*$.
    Since $N_T^{\bs\lambda}(x,V)\in\cf$, we obtain $N_T^{\bs\lambda}(x,V)\cap A\in\cf$ by the Ramsey property of $\cf$. 
    For every $n\in N_T^{\bs\lambda}(x,V)\cap A$, we have $\lambda_n\neq 0$ and $|\lambda_n|\in D$.
    Hence
    \[
        \mu_nT^nx=|\lambda_n|^{-1}\lambda_nT^nx\in D^{-1}\cdot V\subset U.
    \]
    It follows that
    \[
        N_T^{\bs\lambda}(x,V)\cap A\subset N_T^{\bs\mu}(x,U),
    \]
    and thus $x\in\Rec^{\bs\mu}_{\cf}(T)$.
    Since $\bs\mu$ is a unimodular sequence, by Lemma~\ref{lem:T-super-rec}, we have
    \[
        \Rec^{\bs\mu}_{\cf}(T)\subset\operatorname{SRec}^{\mathbb T}_{\cf}(T)=\Rec_{\cf}(T).
    \]
    Therefore, $\Rec^{\bs\lambda}_{\cf}(T)\subset\Rec_{\cf}(T)$.

    On the other hand, assume that $\cf^*$-$\lim_{\lambda_n\neq 0}|\lambda_n|\neq 1$.
    Then there exists $\varepsilon\in(0,1)$ such that
    \[
        E=\{n\in\mathbb N_0\colon \lambda_n\neq 0,\ ||\lambda_n|-1|\geq \varepsilon\}\in\cf.
    \]
    By the Ramsey property, there exist $E_0\subset E$, $E_0\in\cf$, $\rho>1$ and $h\in\{-1,1\}$ such that $|\lambda_n|^h\geq \rho$ for every $n\in E_0$.

    By conditions (a) and (b), there exist sets $F_k\subset E_0$, $k\in\mathbb N_0$, such that $F_k\in\cf$ and
    \[
        |m-n|>\max\{k,l\}
    \]
    whenever $m\in F_k$, $n\in F_l$ and $m\neq n$.
    Since $\cf$ is full (as a family with the CuSP property which is contained in $\cf_{\mathrm{inf}}$), we may assume that $0\notin F_k$ for every $k$.
    Thus the intervals $[m,m+k]$, $m\in F_k$, are pairwise disjoint.

    Let $B$ be the backward shift on $\omega$.
    Define $x=(x_n)_n$ recursively by $x_0=1$ and
    \[
    x_n=
    \begin{cases}
    x_j/\lambda_m,
    &n=m+j,\ m\in F_k,\ 0\leq  j\leq  k,\\
    0,&\text{otherwise}
    \end{cases}\quad (n\geq 1). 
    \]
    This is well-defined since $m>0$ and the intervals are pairwise disjoint.

    For every $m\in F_k$ and $0\leq  j\leq  k$, we have $\lambda_m x_{m+j}=x_j$.
    Hence, for every neighborhood $U$ of $x$, there exists $k\in\mathbb N_0$ such that
    \[
        F_k\subset N_B^{\bs\lambda}(x,U).
    \]
    Consequently, $x\in\Rec^{\bs\lambda}_{\cf}(B)$.

    However, for every $n\geq  1$ with $x_n\neq 0$, the recursive definition gives
    \[
        x_n=(\lambda_{m_1}\cdots\lambda_{m_r})^{-1}
    \]
    for some $r\geq  1$ and $m_1,\dotsc,m_r\in E_0$.
    Indeed, each nonzero coordinate $x_n$ is obtained from some $x_j$ with $j<n$, so repeated substitution must terminate at $x_0=1$.
    Hence
    \[
        |x_n|^h\leq \rho^{-r}\leq \rho^{-1}.
    \]
    It follows that either $x_n=0$ or $|x_n|\leq \rho^{-1}$ or $|x_n|\geq \rho$.
    Thus
    \[
        |x_n-1|\geq \min\{1-\rho^{-1},\rho-1\}>0
    \]
    for every $n\geq  1$.
    Therefore, $x\notin\Rec_{\cf}(B)$, a contradiction.
\end{proof}

As an immediate consequence of Theorem~\ref{thm:Ramsey-removal}, we obtain the following result.

\begin{theorem}\label{thm:removal--rec-pubd-rec}
    Let $\bs\lambda$ be a complex sequence.
    Then for $\cf\in\{\cf_{\mathrm{inf}},\cf_{\mathrm{pubd}},\cf_{\mathrm{pud}},\cf_{\mathrm{ps}}\}$, we have that $\Rec^{\bs\lambda}_{\cf}(T)\subset \Rec_{\cf}(T)$ for every complex topological vector space $X$ and every operator $T\colon X\to X$ if and only if 
    \[
        \cf^*\text{-}\displaystyle\lim_{\lambda_n\neq 0}|\lambda_n|=1. 
    \]
\end{theorem}
\begin{proof}
These four families satisfy the separation condition in Theorem~\ref{thm:Ramsey-removal}, see \cite[Lemma 2.2]{MMP22} for $\cf_{\mathrm{inf}}$, $\cf_{\mathrm{pubd}}$ and $\cf_{\mathrm{pud}}$ and see the proof of \cite[Corollary 3.6]{LRY26} for $\cf_{\mathrm{ps}}$. 
Since they have the CuSP property and the Ramsey property, the result follows from Theorem~\ref{thm:Ramsey-removal}. 
\end{proof}
\subsection{From ordinary recurrence to weighted recurrence}
We investigate complex sequences for which ordinary recurrence implies weighted recurrence. 
We first provide a characterization of complex sequences satisfying the universal preservation property for an arbitrary family. 
Before this, we need a technical lemma. 
Let $\sigma\colon\{0,1\}^{\mathbb{N}_0}\to\{0,1\}^{\mathbb{N}_0}$ be the left shift defined by
\[
\sigma(u_n)_n=(u_{n+1})_n.
\]
The binary shift system $(\{0,1\}^{\mathbb{N}_0},\sigma)$ is then the restriction of the backward shift $B\colon\omega\to\omega$ on the compact subset $\{0,1\}^{\mathbb{N}_0}$\ (i.e., $\sigma=B|_{\{0,1\}^{\mathbb{N}_0}}$). 
It can be checked that for a family $\cf$, a point $\bs u=(u_n)_n$ is $\cf$-recurrent for $\sigma$, if and only if $\{n\in\mathbb N_0\colon [u_0,u_1,\dotsc,u_k]=[u_n,u_{n+1},\dotsc,u_{n+k}]\}\in\cf$ for every $k\in\mathbb N_0$. 

The following lemma shows that return-time sets of $\cf$-recurrent points in completely regular space can be encoded by $\cf$-recurrent points in the binary shift system. 
A similar argument was used in \cite[Proposition~4.2]{LLY26} for actions of countable discrete groups on compact Hausdorff spaces. 
Here we consider $\mathbb N_0$-actions on completely regular spaces and include the proof for completeness.

\begin{lemma}\label{lem:binary-coding}
Let $\cf$ be a family and let $(X,T)$ be a dynamical system where $X$ is a completely regular space. 
Then for every $x\in\Rec_{\cf}(T)$ and every neighborhood $U$ of $x$, there exists $\bs u\in\Rec_{\cf}(\sigma)$ with $u_0=1$ such that
\[
    \{n\in\mathbb N_0\colon u_n=1\}\subset N_T(x,U).
\]
\end{lemma}

\begin{proof}
Fix $x\in\Rec_{\cf}(T)$ and a neighborhood $U$ of $x$. 
By complete regularity, there exists a continuous function $f\colon X\to[0,1]$ such that $f(x)=1$ and $f=0$ on $X\setminus U$. 
Since $\{f(T^nx)\colon n\in\mathbb N_0\}$ is at most countable, we may choose $t\in(0,1)$ such that
\[
    t\notin\{f(T^nx)\colon n\in\mathbb N_0\}.
\]
Define $\bs u\in\{0,1\}^{\mathbb{N}_0}$ by
\[
    u_n=
    \begin{cases}
        1, & f(T^nx)>t,\\
        0, & f(T^nx)<t.
    \end{cases}
\]
Clearly, $u_0=1$ and $\{n\in\mathbb N_0\colon u_n=1\}\subset N_T(x,U)$. 

Fix $k\in\mathbb N_0$. 
By continuity, there exists a neighborhood $W$ of $x$ such that for every $z\in W$ and $0\leq j\leq k$,
\[
    f(T^jz)>t
    \quad\Longleftrightarrow\quad
    f(T^jx)>t.
\]
It follows that
\[
    N_T(x,W)\subset
    \{n\in\mathbb N_0\colon
    [u_0,u_1,\dotsc,u_{k}]
    =[u_n,u_{n+1},\dotsc,u_{n+k}]\}.
\]
Since $x\in\Rec_{\cf}(T)$, the latter set belongs to $\cf$. 
Hence $\bs u\in\Rec_{\cf}(\sigma)$.
\end{proof}

The following proposition reveals a close connection between the universal preservation property and recurrent points in the binary shift system $(\{0,1\}^{\mathbb{N}_0},\sigma)$.

\begin{proposition}\label{prop:general-preservation}
Let $\cf$ be a family and let $\bs\lambda$ be a complex sequence. 
Then $\Rec_{\cf}(T)\subset\Rec_{\cf}^{\bs\lambda}(T)$ for every complex topological vector space $X$ and every operator $T\colon X\to X$ if and only if 
    \[
        \left\{n\in\mathbb N_0\colon u_n=1,\ |\lambda_n-1|<\varepsilon\right\}\in\cf 
    \]
for every $\bs u\in\Rec_{\cf}(\sigma)$ with $u_0=1$, and every $\varepsilon>0$. 
\end{proposition}

\begin{proof}
Assume that $\Rec_{\cf}(T)\subset\Rec_{\cf}^{\bs\lambda}(T)$ for every complex topological vector space $X$ and every operator $T\colon X\to X$. 
Let $\bs u\in\Rec_{\cf}(\sigma)$ with $u_0=1$. 
Consider the operator $T=B\oplus I$ on $\omega\oplus\mathbb C$ and put $x=(\bs u,1)$. 
Then $x\in\Rec_{\cf}(T)$, and we have $x\in\Rec_{\cf}^{\bs\lambda}(T)$. 
Fix $\varepsilon>0$ and choose $\delta\in(0,\min\{\varepsilon,1/2\})$. 
Let
\[
    U=\{z\in\omega\colon |z_0-1|<\delta\}\times B(1,\delta).
\]
Then $N_T^{\bs\lambda}(x,U)\in\cf$. 
For every $n\in N_T^{\bs\lambda}(x,U)$, we have
\[
    |\lambda_n-1|<\delta
    \quad\text{and}\quad
    |\lambda_n u_n-1|<\delta.
\]
Since $\delta<1$ and $u_n\in\{0,1\}$, the second inequality implies that $u_n=1$. 
Consequently,
\[
    N_T^{\bs\lambda}(x,U)
    \subset\{n\in\mathbb N_0\colon u_n=1,\ |\lambda_n-1|<\varepsilon\}.
\]
Thus $\{n\in\mathbb N_0\colon u_n=1,\ |\lambda_n-1|<\varepsilon\}\in\cf$. 

Conversely, fix an operator $T\colon X\to X$ and a point $x\in\Rec_{\cf}(T)$. 
Let $U$ be a neighborhood of $x$. 
Choose a neighborhood $V$ of $x$ and $\varepsilon>0$ such that
\[
    B(1,\varepsilon)\cdot V\subset U.
\]
By Lemma~\ref{lem:binary-coding}, there exists $\bs u\in\Rec_{\cf}(\sigma)$ with $u_0=1$ such that
\[
    \{n\in\mathbb N_0\colon u_n=1\}\subset N_T(x,V).
\]
We have
\[
    \{n\in\mathbb N_0\colon u_n=1,\ |\lambda_n-1|<\varepsilon\}\in\cf.
\]
Moreover,
\[
    \{n\in\mathbb N_0\colon u_n=1,\ |\lambda_n-1|<\varepsilon\}
    \subset N_T^{\bs\lambda}(x,U).
\]
Therefore, $N_T^{\bs\lambda}(x,U)\in\cf$. 
Since $U$ was arbitrary, we conclude that $x\in\Rec_{\cf}^{\bs\lambda}(T)$. 
This completes the proof.
\end{proof}

\begin{remark}
Proposition~\ref{prop:general-preservation} provides a characterization of universal preservation for an arbitrary family $\cf$.
However, this is not particularly tractable, as it involves checking a condition for every $\cf$-recurrent binary sequence, which may be difficult to verify in practice.
\end{remark}

Under a suitable dynamical realization condition, we can obtain a more explicit characterization of universal preservation.
\begin{theorem}\label{thm:general-weighted-rec}
Let $\cf$ and $\mathcal F_0$ be two families satisfying the following conditions:
\begin{enumerate}
    \item[(a)] $\mathcal F_0\subset\cf$ and $\cf$ is full;
    \item[(b)] For every $A\subset\mathbb N_0$, one has $A\in\mathcal F_0$ if and only if there exist a compact dynamical system $(Y,S)$, a point $y\in\Rec_{\cf}(S)$, and a neighborhood $U$ of $y$ such that
    \[
        N_S(y,U)\subset A\cup\{0\}.
    \]
\end{enumerate}
Let $\bs\lambda$ be a complex sequence.
Then the following assertions are equivalent. 
\begin{enumerate}
    \item For every $A\in\mathcal F_0$ and every $\varepsilon>0$, one has $A\cap\{n\in\mathbb N_0\colon |\lambda_n-1|<\varepsilon\}\in\cf$; 

    \item $\Rec_{\cf}(T)\subset\Rec_{\cf}^{\bs\lambda}(T)$ for every complex topological vector space $X$ and every operator $T\colon X\to X$.
\end{enumerate}
Moreover, if $\mathcal F_0$ has the Ramsey property, then the above assertions are also equivalent to: 
\begin{enumerate}
    \item[(3)] $\mathcal F_0^*$-$\displaystyle\lim_n\lambda_n=1$;

    \item[(4)] $\Rec_{\mathcal F_0}(T)=\Rec_{\mathcal F_0}^{\bs\lambda}(T)$ for every complex topological vector space $X$ and every operator $T\colon X\to X$.
\end{enumerate}
\end{theorem}

\begin{proof}
We first show that $\Rec_{\mathcal F_0}(T)=\Rec_{\cf}(T)$ for every complex topological vector space $X$ and every operator $T\colon X\to X$.
Since $\mathcal F_0\subset\cf$, we have $\Rec_{\mathcal F_0}(T)\subset\Rec_{\cf}(T)$.
Conversely, let $x\in\Rec_{\cf}(T)$ and let $U$ be a neighborhood of $x$.
By Lemma~\ref{lem:binary-coding}, there exists $\bs u=(u_n)_n\in\Rec_{\cf}(\sigma)$ with $u_0=1$ such that
\[
    \{n\in\mathbb N_0\colon u_n=1\}
    \subset N_T(x,U).
\]
Taking
\[
    V=\{\bs v\in\{0,1\}^{\mathbb N_0}\colon v_0=1\},
\]
we have
\[
    N_\sigma(\bs u,V)
    =\{n\in\mathbb N_0\colon u_n=1\}
    \subset N_T(x,U).
\]
By condition (b), we obtain $N_T(x,U)\in\mathcal F_0$.
Hence $x\in\Rec_{\mathcal F_0}(T)$, proving the equality.

(1)$\Rightarrow$(2).
Let $\bs u\in\Rec_{\cf}(\sigma)$ with $u_0=1$.
Put
\[
    A=\{n\in\mathbb N_0\colon u_n=1\}.
\]
By condition (b), we have $A\in\mathcal F_0$.
Thus, for every $\varepsilon>0$, condition (1) gives
\[
   \{n\in\mathbb N_0\colon u_n=1,\ |\lambda_n-1|<\varepsilon\}=A\cap\{n\in\mathbb N_0\colon |\lambda_n-1|<\varepsilon\}
    \in\cf.
\]
Proposition~\ref{prop:general-preservation} implies that
\[
    \Rec_{\cf}(T)\subset\Rec_{\cf}^{\bs\lambda}(T)
\]
for every operator $T\colon X\to X$.

(2)$\Rightarrow$(1).
Fix $\varepsilon>0$ and $A\in\mathcal F_0$.
By condition (b), there exist a compact dynamical system $(Y,S)$, a point $y\in\Rec_{\cf}(S)$, and a neighborhood $U$ of $y$ such that
\[
    N_S(y,U)\subset A\cup\{0\}.
\]
By Lemma~\ref{lem:binary-coding}, there exists $\bs u\in\Rec_{\cf}(\sigma)$ with $u_0=1$ such that
\[
    \{n\in\mathbb N_0\colon u_n=1\}
    \subset N_S(y,U).
\]
By (2) and Proposition~\ref{prop:general-preservation}, we have
\[
    \{n\in\mathbb N_0\colon u_n=1\}
    \cap \{n\in\mathbb N_0\colon |\lambda_n-1|<\varepsilon\}\in\cf.
\]
Since $\cf$ is full, we obtain
\[
    A\cap \{n\in\mathbb N_0\colon |\lambda_n-1|<\varepsilon\}\in\cf.
\]

Now suppose that $\mathcal F_0$ has the Ramsey property.

(1)$\Rightarrow$(3).
Fix $\varepsilon>0$ and $A\in\mathcal F_0$.
By (1), we have $A\cap \{n\in\mathbb N_0\colon |\lambda_n-1|<\varepsilon\}\neq\emptyset $.
Thus $\{n\in\mathbb N_0\colon |\lambda_n-1|<\varepsilon\}\in\mathcal F_0^*$, proving (3).

(3)$\Rightarrow$(1).
Fix $\varepsilon>0$ and $A\in\mathcal F_0$.
By (3), we have $\{n\in\mathbb N_0\colon |\lambda_n-1|<\varepsilon\}\in\mathcal F_0^*$.
Since $\mathcal F_0$ has the Ramsey property, we have $A\cap \{n\in\mathbb N_0\colon |\lambda_n-1|<\varepsilon\}\in\mathcal F_0\subset\cf$, which proves (1).

(3)$\Rightarrow$(4).
Fix an operator $T\colon X\to X$.
Let $x\in\Rec_{\mathcal F_0}(T)$ and let $U$ be a neighborhood of $x$.
Choose $\varepsilon>0$ and a neighborhood $V$ of $x$ such that $B(1,\varepsilon)\cdot V\subset U$.
By (3) and the Ramsey property,
\[
    \{n\in\mathbb N_0\colon |\lambda_n-1|<\varepsilon\}\cap N_T(x,V)\in\mathcal F_0.
\]
Since
\[
    \{n\in\mathbb N_0\colon |\lambda_n-1|<\varepsilon\}\cap N_T(x,V)
    \subset N_T^{\bs\lambda}(x,U),
\]
we obtain $x\in\Rec_{\mathcal F_0}^{\bs\lambda}(T)$.

Conversely, let $x\in\Rec_{\mathcal F_0}^{\bs\lambda}(T)$ and let $U$ be a neighborhood of $x$.
Choose $\varepsilon>0$ and a neighborhood $V$ of $x$ such that $B(1,\varepsilon)\cdot V\subset U$.
Choose $\delta\in(0,1)$ such that
\[
    |z-1|<\delta
    \Longrightarrow
    |z^{-1}-1|<\varepsilon.
\]
By (3) and the Ramsey property,
\[
    \{n\in\mathbb N_0\colon |\lambda_n-1|<\delta\}\cap N_T^{\bs\lambda}(x,V)
    \in\mathcal F_0.
\]
For every $n$ in this intersection, we have
\[
    T^nx
    =\lambda_n^{-1}(\lambda_nT^nx)
    \in B(1,\varepsilon)\cdot V
    \subset U.
\]
Hence $x\in\Rec_{\mathcal F_0}(T)$, proving (4).

(4)$\Rightarrow$(2).
By the equality established at the beginning of the proof and $\mathcal F_0\subset\cf$, we obtain
\[
    \Rec_{\cf}(T)
    =\Rec_{\mathcal F_0}(T)
    =\Rec_{\mathcal F_0}^{\bs\lambda}(T)
    \subset\Rec_{\cf}^{\bs\lambda}(T)
\]
for every complex topological vector space $X$ and every operator $T\colon X\to X$.
\end{proof}

\begin{remark}
Theorem~\ref{thm:general-weighted-rec} remains valid if the operators in assertions (2) and (4) are replaced by arbitrary continuous self-maps of complex topological vector spaces. 
Indeed, the proof does not rely on the linearity of maps.
Let $T$ be an operator on a complex topological vector space $X$. 
    As shown at the beginning of the proof of Theorem~\ref{thm:general-weighted-rec}, conditions (a) and (b) imply that
    \[
        \Rec_{\mathcal F_0}(T)=\Rec_{\cf}(T)
    \]
    Thus, by Theorem~\ref{thm:realization}, we obtain that 
    
\[
\Rec(T)
    =
    \Rec_{\cf_{\mathrm {ip}}}(T),
    \quad
    \Rec_{\cf_{\mathrm{pubd}}}(T)
    =
    \Rec_{\cf_{\mathrm D}}(T),
    \quad
    \Rec_{\cf_{\mathrm{pud}}}(T)
    =
    \Rec_{\mathcal E(\cf_{\mathrm{pud}})}(T),
\]
\[
    \Rec_{\cf_{\mathrm{ps}}}(T)
    =
    \Rec_{\cf_{\mathrm{qc}}}(T)\quad\text{ and }
    \quad
    \Rec_{\cf_{\mathrm s}}(T)
    =
    \Rec_{\cf_{\mathrm{dcs}}}(T). 
\]
\end{remark}

In \cite[Theorem~8.7]{BGLP22} (see also Theorem~\ref{thm:bglp22-lambda}), Bonilla et al.\ showed that every geometric sequence $(\lambda^n)_n$ with $\lambda\in\mathbb T$ preserves $\cf$-recurrence for any family $\cf$ with the CuSP property.
We now provide complete combinatorial characterizations of the complex sequences preserving ordinary, reiterative, U-frequent and piecewise syndetic recurrence, thereby proving Theorem~\ref{thm:main-rec}.

\begin{theorem}\label{thm:preserve--rec-pubd-rec}
Let $\bs\lambda$ be a complex sequence.
Then the following assertions hold.
\begin{enumerate}
    \item $\Rec(T)=\Rec^{\bs\lambda}(T)$
    holds for every complex topological vector space $X$ and every operator $T\colon X\to X$ if and only if
    \[
        \cf_{\mathrm{ip}}^*\text{-}\lim_n\lambda_n=1
        \quad\text{and}\quad
        |\lambda_n|\to1
        \text{ along the nonzero terms};
    \]

    \item $\Rec_{\cf_{\mathrm{pubd}}}(T)
        =\Rec_{\cf_{\mathrm{pubd}}}^{\bs\lambda}(T)$
    holds for every complex topological vector space $X$ and every operator $T\colon X\to X$ if and only if
    \[
        \cf_{\mathrm{D}}^*\text{-}\lim_n\lambda_n=1
        \quad\text{and}\quad
        \cf_{\mathrm{lbd1}}\text{-}\lim_{\lambda_n\neq0}|\lambda_n|=1;
    \]

    \item $\Rec_{\cf_{\mathrm{pud}}}(T)
        =\Rec_{\cf_{\mathrm{pud}}}^{\bs\lambda}(T)$
    holds for every complex topological vector space $X$ and every operator $T\colon X\to X$ if and only if
    \[
        \mathcal E(\cf_{\mathrm{pud}})^*\text{-}\lim_n\lambda_n=1
        \quad\text{and}\quad
        \cf_{\mathrm{ld1}}\text{-}\lim_{\lambda_n\neq0}|\lambda_n|=1; 
    \]
    \item $\Rec_{\cf_{\mathrm{ps}}}(T)
        =\Rec_{\cf_{\mathrm{ps}}}^{\bs\lambda}(T)$
    holds for every complex topological vector space $X$ and every operator $T\colon X\to X$ if and only if
    \[
        \cf_{\mathrm{qc}}^*\text{-}\lim_n\lambda_n=1
        \quad\text{and}\quad
        \cf_{\mathrm{ts}}\text{-}\lim_{\lambda_n\neq0}|\lambda_n|=1. 
    \]
\end{enumerate}
\end{theorem}

\begin{proof}
This follows from Theorem~\ref{thm:removal--rec-pubd-rec}, Theorem~\ref{thm:general-weighted-rec}, Theorem~\ref{thm:realization}, and the fact that $\cf_{\mathrm{ip}}$, $\cf_{\mathrm D}$, $\mathcal E(\cf_{\mathrm{pud}})$ and $\cf_{\mathrm{qc}}$ have the Ramsey property.
\end{proof}

\begin{remark}\label{rem:syndetic}
    For uniform recurrence, by Theorem~\ref{thm:realization}, taking $(\cf,\cf_0)=(\cf_{\mathrm s}, \cf_{\mathrm{dcs}})$ in Theorem~\ref{thm:general-weighted-rec}, we obtain that 
    $\Rec_{\cf_{\mathrm s}}(T)\subset\Rec_{\cf_{\mathrm s}}^{\bs\lambda}(T)$ for every complex topological vector space $X$ and every operator $T\colon X\to X$ if and only if one has $A\cap\{n\in\mathbb N_0\colon |\lambda_n-1|<\varepsilon\}\in\cf_{\mathrm s}$ for every $A\in\cf_{\mathrm{dcs}}$ and every $\varepsilon>0$. 
Since $\cf_{\mathrm{dcs}}$ does not have the Ramsey property, this characterization does not directly reduce to convergence along $\cf_{\mathrm{dcs}}^*$.
\end{remark}

\begin{question}
Remark~\ref{rem:syndetic} provides a complete characterization of the universal preservation of uniform recurrence.
Can one also characterize the complex sequences $\bs\lambda$ for which
\[
    \Rec_{\cf_{\mathrm s}}^{\bs\lambda}(T)
    \subset \Rec_{\cf_{\mathrm s}}(T)
\]
holds for every complex topological vector space $X$ and every operator $T\colon X\to X$?
\end{question}

In \cite[Remark~6.4]{BGLP22}, Bonilla et al.\ pointed out that the Le\'on--M\"uller result holds for $\cf_{\mathrm{ip}}^*$-recurrence, that is, $\Rec_{\cf_{\mathrm{ip}}^*}(T)=\Rec_{\cf_{\mathrm{ip}}^*}(\lambda T)$ for every $\lambda\in\mathbb T$ and every operator $T$ on Fr\'echet spaces, by using the product recurrence of $\cf_{\mathrm{ip}}^*$-recurrent vectors and the Le\'on--M\"uller result for ordinary recurrence (see Theorem~\ref{thm:LM-recurrence}).
In other words, every geometric sequence $(\lambda^n)_n$ with $\lambda\in\mathbb T$ preserves $\cf_{\mathrm{ip}}^*$-recurrence.
We now give, on complex topological vector spaces, a direct and complete characterization of weight sequences preserving $\cf$-recurrence provided that $\cf$ is a filter. 

\begin{proposition}\label{prop:filter-preservation}
Let $\cf$ be a filter (including $\cf^*_{\mathrm{ip}}$, $\Delta^*$) and let $\bs\lambda$ be a complex sequence. 
Then $\RecF(T)=\RecF^{\bs\lambda}(T)$ for every complex topological vector space $X$ and every operator $T\colon X\to X$ if and only if 
\[
    \cf\text{-}\lim_n\lambda_n=1. 
\]
\end{proposition}

\begin{proof}
Assume that $\RecF(T)=\RecF^{\bs\lambda}(T)$ for every complex topological vector space $X$ and every operator $T\colon X\to X$. 
Consider the identity operator $I\colon\mathbb C\to\mathbb C$. 
Since $1\in\RecF(I)$, we have $1\in\RecF^{\bs\lambda}(I)$. 
Hence, for every neighborhood $D$ of $1$, we have $\{n\in\mathbb N_0\colon \lambda_n\in D\}=N^{\bs\lambda}_I(1,D)\in\cf$, which gives $\cf\text{-}\lim_n\lambda_n=1$.

Conversely, fix an operator $T\colon X\to X$. 
Let $x\in\RecF(T)$ and let $U$ be a neighborhood of $x$. 
Choose a neighborhood $V$ of $x$ and a neighborhood $D$ of $1$ such that $D\cdot V\subset U$. 
Put
\[
    A=\{n\in\mathbb N_0\colon \lambda_n\in D\},\quad B=N_T(x,V).
\]
We have $A\in\cf$, and since $x\in\RecF(T)$, we have $B\in\cf$. 
As $\cf$ is a filter, $A\cap B\in\cf$. 
Moreover,
\[
    A\cap B\subset N_T^{\bs\lambda}(x,U).
\]
Thus $x\in\RecF^{\bs\lambda}(T)$.

Let $x\in\RecF^{\bs\lambda}(T)$ and let $U$ be a neighborhood of $x$. 
Choose a neighborhood $V$ of $x$ and a neighborhood $D$ of $1$ such that $D^{-1}\cdot V\subset U$. 
Put
\[
    A=\{n\in\mathbb N_0\colon \lambda_n\in D\},\quad B=N_T^{\bs\lambda}(x,V).
\]
Again, $A,B\in\cf$, so $A\cap B\in\cf$. 
Since
\[
    A\cap B\subset N_T(x,U),
\]
we obtain $x\in\RecF(T)$. 
Therefore, $\RecF(T)=\RecF^{\bs\lambda}(T)$.
\end{proof}

\begin{remark}
For every $\lambda\in\mathbb T$, one has $\Delta^*\text{-}\lim_n\lambda^n=1$, which follows directly from the compactness of $\mathbb T$ and the definition of $\Delta$-sets.
Since $\cf_{\mathrm{ip}}\subset\Delta$, we have $\cf_{\mathrm{ip}}^*\text{-}\lim_n\lambda^n=1$.
Thus, by Proposition~\ref{prop:filter-preservation}, for every complex topological vector space $X$, every operator $T\colon X\to X$ and every $\lambda\in\mathbb T$, we have
\[
    \Rec_{\cf_{\mathrm{ip}}^*}(T)=\Rec_{\cf_{\mathrm{ip}}^*}(\lambda T)
    \quad\text{and}\quad
    \Rec_{\Delta^*}(T)=\Rec_{\Delta^*}(\lambda T).
\]
\end{remark}

\begin{remark}
By Theorems~\ref{thm:realization} and \ref{thm:general-weighted-rec}, together with Proposition~\ref{prop:filter-preservation}, we see that the following assertions are equivalent.
\begin{enumerate}
    \item $\Rec_{\cf_{\mathrm{ip}}}(T)=\Rec_{\cf_{\mathrm{ip}}}^{\bs\lambda}(T)$ for every complex topological vector space $X$ and every operator $T\colon X\to X$;
    \item $\Rec_{\cf_{\mathrm{ip}}^*}(T)=\Rec_{\cf_{\mathrm{ip}}^*}^{\bs\lambda}(T)$ for every complex topological vector space $X$ and every operator $T\colon X\to X$;
    \item $\cf_{\mathrm{ip}}^*\text{-}\lim_n\lambda_n=1$.
\end{enumerate}
The same conclusion holds for $\cf_{\mathrm D}$ and $\cf_{\mathrm{qc}}$ and their respective dual families.
Thus, different families can share the same class of scalar sequences preserving their corresponding recurrence properties.
\end{remark}

We conclude this section by considering direct sum operators whose coordinates are weighted by different sequences.
Let $\cf$ be a family and let $\bs\lambda^{(1)},\bs\lambda^{(2)},\dotsc, \bs\lambda^{(m)}$ be complex sequences. 
For a collection $X_j$ of complex topological vector spaces and a collection $T_j\colon X_j\to X_j$ of operators ($j=1,2,\dotsc,m$), we denote $[\bs\lambda]=(\bs\lambda^{(1)},\bs\lambda^{(2)},\dotsc, \bs\lambda^{(m)})$ and 
\[
    \RecF^{[\bs\lambda]}\biggl(\bigoplus_{j=1}^m T_j\biggr)=\biggl\{x\in\bigoplus_{j=1}^m X_j\colon \bigcap_{j=1}^mN_{T_j}^{\bs\lambda^{(j)}}(x_j,U_j)\in\cf, \ \forall \text{ neighborhood }U_j\text{ of }x_j\biggr\}. 
\]
Since the characterizations of weighted recurrence obtained in Theorem~\ref{thm:preserve--rec-pubd-rec} and Proposition~\ref{prop:filter-preservation} are formulated in terms of convergence along filters, they readily extend to finitely many weight sequences acting coordinatewise on direct sum operators.
More precisely, we have the following result.

\begin{theorem}\label{thm:multi-characterization}
Let $m\in\mathbb N$ and let $\bs\lambda^{(1)},\dotsc,\bs\lambda^{(m)}$ be complex sequences.
Suppose that $\cf\in\{\cf_{\mathrm{inf}},\cf_{\mathrm{pubd}},\cf_{\mathrm{pud}},\cf_{\mathrm{ps}}\}$, or that $\cf$ is a filter.
Then the following assertions are equivalent.
\begin{enumerate}
    \item For every collection of operators $T_1,\dotsc,T_m$ on complex topological vector spaces, one has
    \[
        \RecF\biggl(\bigoplus_{j=1}^m T_j\biggr)
        =
        \Rec_{\cf}^{[\bs\lambda]}
        \biggl(\bigoplus_{j=1}^m T_j\biggr); 
    \]
    \item For every complex topological vector space $X$ and every operator $T\colon X\to X$, one has
    \[
        \RecF(T)=\RecF^{\bs\lambda^{(j)}}(T),\quad 1\leq j\leq m.
    \]
\end{enumerate}
\end{theorem}

\begin{proof}
(1)$\Rightarrow$(2).
Fix $j\in\{1,\ldots,m\}$ and let $T$ be an operator on a complex topological vector space $X$.
Consider the direct sum $S=\bigoplus_{i=1}^m T$ on $X^m$.
For each $x\in X$, let $\widetilde{x}\in X^m$ be the vector whose $j$-th coordinate is $x$ and whose other coordinates are zero.
Then
\[
\widetilde{x}\in\RecF(S)
\iff x\in\RecF(T)
\]
and
\[
\widetilde{x}\in\RecF^{[\bs\lambda]}(S)
\iff x\in\RecF^{\bs\lambda^{(j)}}(T).
\]
The equality in (1) therefore yields
\[
\RecF(T)=\RecF^{\bs\lambda^{(j)}}(T).
\]
Since $j$ is arbitrary, (2) follows.

(2)$\Rightarrow$(1).
First suppose that $\cf$ is a filter.
By Proposition~\ref{prop:filter-preservation}, we have
\[
    \cf\text{-}\lim_n\lambda_n^{(j)}=1
    \quad (1\leq  j\leq  m).
\]
Since $\cf$ is a filter, all the weight sequences converge simultaneously to $1$ along $\cf$.
The same argument as in the proof of Proposition~\ref{prop:filter-preservation}, applied coordinatewise, gives (1).

Now suppose that $\cf\in\{\cf_{\mathrm{inf}},\cf_{\mathrm{pubd}},\cf_{\mathrm{pud}},\cf_{\mathrm{ps}}\}$ and let $\cf_0$ be the corresponding family in Theorem~\ref{thm:realization}.
By Theorem~\ref{thm:preserve--rec-pubd-rec}, every $\bs\lambda^{(j)}$ converges to $1$ along $\cf_0^*$.
Since $\cf_0$ has the Ramsey property, $\cf_0^*$ is a filter.
Hence, for every $\varepsilon>0$,
\[
    \left\{
    n\in\mathbb N_0\colon 
    |\lambda_n^{(j)}-1|<\varepsilon
    \text{ for all }1\leq  j\leq  m
    \right\}
    \in\cf_0^*.
\]
The preservation inclusion follows as in the proof of Theorem~\ref{thm:general-weighted-rec}.

For the reverse inclusion, the corresponding modulus conditions and the filter property of $\cf^*$ allow us to normalize all weights simultaneously.
Moreover, the proof of Lemma~\ref{lem:T-super-rec} extends to the coordinatewise action of $\mathbb T^m$, giving
\[
    \operatorname{SRec}_{\cf}^{\mathbb T^m}
    \biggl(\bigoplus_{j=1}^m T_j\biggr)
    =
    \RecF\biggl(\bigoplus_{j=1}^m T_j\biggr).
\]
The reverse inclusion then follows as in the proof of Theorem~\ref{thm:Ramsey-removal}.
\end{proof}

\section{Weighted Recurrence via Distal Dynamics}
In this section, we use product recurrence of distal sequences and asymptotic perturbations to obtain sufficient conditions for the preservation of weighted $\cf$-recurrence for families $\cf\subset\cf_{\mathrm{inf}}$ with the CuSP property. Combined with the $\mathbb T$-super-recurrence result (Lemma~\ref{lem:T-super-rec}) from Section~3, this yields Theorem~\ref{thm:main-distal-points}.
We also extend Theorem~\ref{thm:main-distal-points} to finitely many weight sequences acting coordinatewise on direct sums of operators.

We begin with a removal result that will be combined with the preservation theorem below.
\begin{proposition}\label{prop:tends-to-1-removal}
    Let $\bs\lambda$ be a complex sequence such that $|\lambda_n|\to 1$ along the nonzero terms. 
    Then for every complex topological vector space $X$, every operator $T\colon X\to X$ and every family $\cf\subset \cf_{\mathrm{inf}}$ with the CuSP property, one has 
    \[
        \Rec_{\cf}^{\bs\lambda}(T)\subset \RecF(T). 
    \]
\end{proposition}
\begin{proof}
    Consider the sequence $\bs\mu=(\mu_n)_n$ defined by
\[
\mu_n=
\begin{cases}
\lambda_n/|\lambda_n|,&\lambda_n\neq 0,\\
1,&\lambda_n=0.
\end{cases}
\]
Since $\cf$ has the CuSP property and is contained in $\cf_{\mathrm{inf}}$, it is full. 
Since for every $n\in\mathbb N_0$ with $\lambda_n\neq 0$, $\mu_n/\lambda_n=1/|\lambda_n|\to 1$, by Proposition~\ref{prop:tendstoone}, we have $\Rec^{\bs\lambda}_{\cf}(T)\subset\Rec^{\bs\mu}_{\cf}(T)$. 
Since $\bs\mu$ is a unimodular sequence, by Lemma~\ref{lem:T-super-rec}, we have $\Rec^{\bs\lambda}_{\cf}(T)\subset\Rec^{\bs\mu}_{\cf}(T)\subset\operatorname{SRec}^{\mathbb T}_{\cf}(T)=\RecF(T)$.
\end{proof}

\begin{remark}
The assumption $\cf\subset\cf_{\mathrm{inf}}$ in the preceding proposition cannot be omitted. 
Indeed, consider the family
\[
\cf=\{A\subset\mathbb N_0\colon A\setminus\{0\}\neq\emptyset\},
\]
which has the CuSP property but is not contained in $\cf_{\mathrm{inf}}$. 
Let $T\colon\mathbb C\to\mathbb C$ be defined by $Tz=z/2$, and let $\bs\lambda=(\lambda_n)_n$ be given by $\lambda_1=2$ and $\lambda_n=1$ for all $n\neq 1$. 
Clearly, $|\lambda_n|\to1$. 

For $x=1$, we have $\lambda_1Tx=x$, and hence $x\in\RecF^{\bs\lambda}(T)$. 
On the other hand, $T^nx=2^{-n}\to 0$. 
Thus there exists a neighborhood $U$ of $x$ such that $N_T(x,U)=\{0\}\notin\cf$. 
Thus $x\notin\RecF(T)$, showing that the CuSP property alone does not suffice. 
\end{remark}

We then formulate a sufficient condition on complex sequences ensuring the preservation for every family $\cf\subset\cf_{\mathrm{inf}}$ with the CuSP property. 
Treating a bounded complex sequence $\bs\lambda$ as a vector in $\omega$, we write 
\[
    \Sigma_{\bs\lambda}=\overline{\operatorname{Orb}(\bs\lambda,B)}, 
\]
where $B$ is the backward shift on $\omega$. 
Then $(\Sigma_{\bs\lambda},B)$ is a compact dynamical system. 

Recall that the condition in Proposition~\ref{prop:general-preservation}
is satisfied whenever $(\bs u,\bs\lambda)$ is an $\cf$-recurrent
point of $(\{0,1\}^{\mathbb N_0}\times \Sigma_{\bs\lambda},\sigma\times B)$
for every $\bs u\in\Rec_{\cf}(\sigma)$ with $u_0=1$, provided that $\lambda_0=1$.
By Theorem~\ref{thm:distal-points}, this holds whenever $\bs\lambda$ is distal
and $\cf$ has the CuSP property.
In fact, the distality assumption can be weakened: it suffices that $\bs\lambda$
be asymptotic to a distal sequence.
This yields the following extension.

\begin{theorem}\label{thm:distal-weighted-rec}
Let $\bs\lambda$ be a complex sequence. 
If there exists a bounded complex sequence $\bs\mu$ which is distal in $(\Sigma_{\bs\mu},B)$ with $\mu_0=1$ and $\bs\lambda-\bs \mu\in c_0$, then for every complex topological vector space $X$, every operator $T\colon X\to X$ and every family $\cf\subset\cf_{\mathrm{inf}}$ with the CuSP property, one has
\[
    \RecF(T)\subset\RecF^{\bs\lambda}(T).
\]
\end{theorem}

\begin{proof}
By Proposition~\ref{prop:general-preservation}, it suffices to show that for every
$\bs u\in\Rec_{\cf}(\sigma)$ with $u_0=1$ and every $\varepsilon>0$, one has
\[
    \{n\in\mathbb N_0\colon u_n=1,\ |\lambda_n-1|<\varepsilon\}\in\cf.
\]
Fix such a $\bs u$ and $\varepsilon>0$.
Since $\bs\mu$ is distal and $\cf$ has the CuSP property,
Theorem~\ref{thm:distal-points} yields
\[
    (\bs u,\bs\mu)
    \in\Rec_{\cf}(\sigma\times B).
\]
As $u_0=\mu_0=1$, it follows that
\[
    A:=
    \{n\in\mathbb N_0\colon 
    u_n=1,\ |\mu_n-1|<\varepsilon/2\}
    \in\cf.
\]
Since $\lambda_n-\mu_n\to0$, there exists $N\in\mathbb N_0$ such that
\[
    |\lambda_n-\mu_n|<\varepsilon/2
    \quad(n\geq  N).
\]
Consequently,
\[
\begin{aligned}
    A\cap[N,\infty)
    &\subset
    \{n\in\mathbb N_0\colon 
    u_n=1,\ |\lambda_n-1|<\varepsilon\}.
\end{aligned}
\]
Since $\cf$ is full, $A\cap[N,\infty)\in\cf$.
By upward heredity,
\[
    \{n\in\mathbb N_0\colon 
    u_n=1,\ |\lambda_n-1|<\varepsilon\}
    \in\cf.
\]
The conclusion follows from Proposition~\ref{prop:general-preservation}.
\end{proof}

\begin{remark}\ 
\begin{enumerate}
    \item Theorem~\ref{thm:distal-weighted-rec} remains valid for every continuous map
$T\colon X\to X$ where $X$ is a complex topological vector space, without requiring $T$ to be linear; 
    \item The assumption $\mu_0=1$ in Theorem~\ref{thm:distal-weighted-rec}
cannot be omitted.
Indeed, suppose that $\bs\mu$ is distal and $\bs\lambda-\bs\mu\in c_0$.
By Theorem~\ref{thm:product-rec}, distal points are $\cf_{\mathrm{ip}}^*$-recurrent, we have
\[
    \cf_{\mathrm{ip}}^*
    \text{-}\lim_n\mu_n=\mu_0.
\]
As $\lambda_n-\mu_n\to0$, it follows that
\[
    \cf_{\mathrm{ip}}^*
    \text{-}\lim_n\lambda_n=\mu_0.
\]
On the other hand, if $\Rec(T)\subset\Rec^{\bs\lambda}(T)$ for every complex topological vector space $X$ and every operator $T\colon X\to X$, then Theorem~\ref{thm:general-weighted-rec} implies
\[
    \cf_{\mathrm{ip}}^*
    \text{-}\lim_n\lambda_n=1.
\]
Consequently, $\mu_0=1$; 
\item In Theorem~\ref{thm:distal-weighted-rec}, we assume that $\bs\lambda-\bs\mu\in c_0$.
Since $\bs\mu$ is distal, $\bs\lambda$ is distal if and only if $\bs\lambda=\bs\mu$. 
So $\bs\lambda$ can not be distal in general. 
\end{enumerate}
\end{remark}

\begin{proof}[Proof of Theorem~\ref{thm:main-distal-points}]
    This follows by combining Theorem~\ref{thm:distal-weighted-rec} and Proposition~\ref{prop:tends-to-1-removal}. 
\end{proof}

We conclude this section with a finite-weights extension of Theorem~\ref{thm:main-distal-points}.

\begin{theorem}\label{thm:multi-distal}
Let $m\in\mathbb N$ and let
$\bs\lambda^{(1)},\dotsc,\bs\lambda^{(m)}$
be complex sequences.
Suppose that for each $1\leq  j\leq  m$, there exists a bounded distal sequence $\bs\mu^{(j)}$ such that $\mu_0^{(j)}=1$ and $\bs\lambda^{(j)}-\bs\mu^{(j)}\in c_0$. 
Then, for every family $\cf\subset\cf_{\mathrm{inf}}$ with the CuSP property and every finite family of operators $T_1,\dotsc,T_m$ on complex topological vector spaces, one has
\[
    \RecF\biggl(\bigoplus_{j=1}^m T_j\biggr)
    \subset
    \Rec_{\cf}^{[\bs\lambda]}
    \biggl(\bigoplus_{j=1}^m T_j\biggr).
\]
If, in addition,
$|\lambda_n^{(j)}|\to1$ along the nonzero terms of $\bs\lambda^{(j)}$ for every $1\leq  j\leq  m$, then 
\[
    \RecF\biggl(\bigoplus_{j=1}^m T_j\biggr)=
    \Rec_{\cf}^{[\bs\lambda]}
    \biggl(\bigoplus_{j=1}^m T_j\biggr).
\]
\end{theorem}

\begin{proof}
Since products of distal points are distal,
\[
    (\bs\mu^{(1)},\dotsc,\bs\mu^{(m)})
\]
is distal in the product system $\prod_{j=1}^m(\Sigma_{\bs\mu^{(j)}},B)$.
By Theorem~\ref{thm:distal-points}, for every $\bs u\in\Rec_{\cf}(\sigma)$ with $u_0=1$,
the point
\[
    (\bs u,\bs\mu^{(1)},\dotsc,\bs\mu^{(m)})
\]
is $\cf$-recurrent.
As $\bs\lambda^{(j)}-\bs\mu^{(j)}\in c_0$ for every $j$, the same argument as in the proof of Theorem~\ref{thm:distal-weighted-rec} gives the preservation inclusion.

Under the additional modulus assumptions, the weights can be replaced simultaneously by their unimodular parts.
The proof of Lemma~\ref{lem:T-super-rec} extends to the coordinatewise action of $\mathbb T^m$ (see also the proof of Theorem~\ref{thm:multi-characterization}), yielding the reverse inclusion.
\end{proof}

\section{Applications}
In this section, we illustrate Theorem~\ref{thm:main-distal-points} through several examples.
We first recover some known invariance results for recurrence and establish a polynomial-phase result for $\cf$-recurrence.
We then study the structure of the class of distal sequences and construct further examples.

Under suitable assumptions on a family $\cf$, the equality $\RecF(T)=\RecF(T^p)$ was established in \cite[Theorem~8.7]{BGLP22}.
We give another derivation using Theorem~\ref{thm:main-distal-points}.
\begin{example}\label{exam:power}
    Let $p\in\mathbb N$ and let $\lambda_n=1$ if $p|n$, and $\lambda_n=0$ otherwise. 
    Then $\Sigma_{\bs\lambda}$ is a finite set and $B$ acts as a permutation. 
    So $\bs\lambda$ is distal in $(\Sigma_{\bs\lambda},B)$. 
    By Theorem~\ref{thm:main-distal-points}, for every complex topological vector space $X$, every operator $T\colon X\to X$ and every family $\cf\subset\cf_{\mathrm{inf}}$ with the CuSP property, one has $\RecF(T)=\RecF^{\bs\lambda}(T)$. 
    If in addition, for every $A\subset \mathbb N_0$, one has $A\in\cf$ if and only if $pA\in\cf$, then $\RecF^{\bs\lambda}(T)=\RecF(T^p)$. 
    In this case, we obtain 
    \[
        \RecF(T)=\RecF(T^p). 
    \]
\end{example}

For a function $f\colon \mathbb N_0\to\mathbb R$, we denote $\bs e_f=(e^{2\pi if(n)})_n$, the unimodular sequence with $f$ as its phase. 
For a unimodular sequence $(u_n)_n$, define $D(u_n)_n=(u_{n+1}/u_n)_n$. 
The map $D\colon\mathbb T^{\mathbb N_0}\to\mathbb T^{\mathbb N_0}$ is continuous and commutes with $B$. 
The following is an analogue of Theorem~\ref{thm:polynomial-hypercyclic}, for $\cf$-recurrence. 
\begin{example}\label{exam:polynomial}
    Let $P$ be a real polynomial with $P(0)=0$. 
    If $P=0$, then $\bs e_P=\bs 1$, so $\bs e_P$ is a distal point of $(\Sigma_{\bs e_P},B)$. 
    Suppose that $d=\deg P\geq1$. 
    Let $\bs e_f\in\Sigma_{\bs e_P}$ be proximal to $\bs e_P$, where $f$ is a real-valued function. 
    Put $g=f-P$. 
    Note that $D^d\bs e_P$ is a constant sequence and $D$ commutes with $B$. 
    We have
    \[
        D^d(B^m\bs e_P)
        =
        B^mD^d\bs e_P
        =
        D^d\bs e_P,\quad m\in\mathbb N_0. 
    \]
    Since $D$ is continuous, we have $D^d\bs\mu=D^d\bs e_P$ for every $\bs\mu\in\Sigma_{\bs e_P}$. 
    In particular, we have 
    \[
        D^d\bs e_f=D^d\bs e_P.
    \]
This gives that $D^d\bs e_g=D^d\bs e_f D^d\overline{\bs e_P}=\bs 1$. 
    Since $\bs e_f$ and $\bs e_P$ are proximal, there exists a sequence $(m_j)_j$ in $\mathbb N_0$ such that
    \[
        B^{m_j}\bs e_g\to\bs 1.
    \]
    By the continuity of $D$ and the fact that $DB=BD$, we have
    \[
        B^{m_j}D^k\bs e_g
        =
        D^kB^{m_j}\bs e_g
        \to\bs 1
        \quad(0\leq k\leq d).
    \]
    Since $D^d\bs e_g=\bs 1$, the sequence $D^{d-1}\bs e_g$ is constant. 
    The preceding convergence implies $D^{d-1}\bs e_g=\bs 1$. 
    Repeating this argument, we obtain $D^{d-2}\bs e_g=\bs 1$, and eventually $\bs e_g=\bs 1$. 
    Thus $\bs e_f=\bs e_P$, proving that $\bs e_P$ is a distal point of $(\Sigma_{\bs e_P},B)$. 
    Since $P(0)=0$, and $\bs e_P$ is a unimodular sequence, by Theorem~\ref{thm:main-distal-points}, for every complex topological vector space $X$, every operator $T\colon X\to X$ and every family $\cf\subset \cf_{\mathrm{inf}}$ with the CuSP property, one has 
    \[
        \RecF(T)=\RecF^{\bs e_P}(T). 
    \]
    In particular, let $\lambda=e^{2\pi i\theta}\in\mathbb T$. 
        Considering the real polynomial $P(z)=\theta z$, for every complex topological vector space $X$, every operator $T\colon X\to X$ and every family $\cf\subset \cf_{\mathrm{inf}}$ with the CuSP property, one has 
        \[
            \RecF(T)=\RecF^{\bs e_P}(T)=\RecF(\lambda T). 
        \]
Thus, Theorem~\ref{thm:bglp22-lambda} is recovered as a special case. 
\end{example}

\begin{remark}
    In Theorem~\ref{thm:main-distal-points}, the assumption $\cf\subset\cf_{\mathrm{inf}}$ is used only to handle the $c_0$-perturbation and to obtain the removal inclusion.
In Examples~\ref{exam:power} and~\ref{exam:polynomial}, however, no $c_0$-perturbation is involved, and the corresponding removal inclusions follow directly.
Therefore, the assumption $\cf\subset\cf_{\mathrm{inf}}$ can be omitted in both examples.
\end{remark}

We next turn to the structure of the class of distal sequences.
We begin with a dynamical representation of such sequences.

\begin{lemma}\label{lem:distal-sequences}
Let $\bs\lambda$ be a bounded complex sequence.
Then $\bs\lambda$ is a distal point of $(\Sigma_{\bs\lambda},B)$ if and only if there exist a compact dynamical system $(Y,S)$, a distal point $y\in Y$, and a continuous function $\varphi\colon Y\to\mathbb C$ such that
    \[
        \bs\lambda=(\varphi(S^ny))_n. 
    \]
\end{lemma}

\begin{proof}
Suppose that $\bs\lambda=(\varphi(S^ny))_n$.
Let $Y_0=\overline{\operatorname{Orb}(y,S)}$ and define
\[
    \Phi\colon Y_0\to\omega,
    \quad
    \Phi(u)=(\varphi(S^nu))_n.
\]
This map is continuous, $\Phi(y)=\bs\lambda$, and $\Phi S=B\Phi$.
Since the orbit of $y$ is dense in $Y_0$ and $Y_0$ is compact, its image is exactly $\Sigma_{\bs\lambda}$.
Thus $(\Sigma_{\bs\lambda},B)$ is a factor of $(Y_0,S)$.
Since distal points are preserved under factor maps, $\bs\lambda=\Phi(y)$ is a distal point of $(\Sigma_{\bs\lambda},B)$.

Conversely, suppose that $\bs\lambda$ is distal.
Consider $(Y,S)=(\Sigma_{\bs\lambda},B)$, take $y=\bs\lambda$, and define $\varphi\colon Y\to\mathbb C$ by $\varphi(\bs z)=z_0$.
Then $\varphi(S^ny)=\lambda_n$ for every $n\in\mathbb N_0$.
\end{proof}

We now examine the algebraic and topological structure of bounded distal sequences.

\begin{proposition}\label{prop:mathscrD}
The class $\mathscr D=\{\bs\lambda\in\ell^\infty\colon\bs\lambda\text{ is distal in }(\Sigma_{\bs\lambda},B)\}$ is a unital commutative $C^*$-subalgebra of $\ell^\infty$.
\end{proposition}

\begin{proof}
We first show that $\mathscr D$ is closed under continuous pointwise operations.
Let $\bs\lambda,\bs\mu\in\mathscr D$, and let $f\colon\mathbb C^2\to\mathbb C$ be continuous.
Since $\bs\lambda$ and $\bs\mu$ are bounded and $f$ is continuous, the sequence $(f(\lambda_n,\mu_n))_n$ is bounded.
Since $(\bs\lambda,\bs\mu)$ is distal in $(\Sigma_{\bs\lambda}\times\Sigma_{\bs\mu},B\times B)$, Lemma~\ref{lem:distal-sequences} implies that $\bigl(f(\lambda_n,\mu_n)\bigr)_n$ is distal.
Hence $(f(\lambda_n,\mu_n))_n\in\mathscr D$.

We next show that $\mathscr D$ is norm-closed in $\ell^\infty$.
Let $(\bs a^{(j)})_j$ be a sequence in $\mathscr D$ converging uniformly to $\bs a$.
Fix $m\in\mathbb N_0$ and $\varepsilon>0$.
Choose $j$ such that
\[
    \|\bs a^{(j)}-\bs a\|_\infty<\varepsilon/3.
\]
By Theorem~\ref{thm:product-rec}, $\bs a^{(j)}$ is $\cf_{\mathrm{ip}}^*$-recurrent, so
\[
    A=
    \Bigl\{
    n\in\mathbb N_0\colon
    |a_{n+k}^{(j)}-a_k^{(j)}|<\varepsilon/3
    \text{ for }0\leq k\leq m
    \Bigr\}
    \in\cf_{\mathrm{ip}}^*.
\]
For every $n\in A$ and $0\leq k\leq m$, we have
\[
\begin{aligned}
    |a_{n+k}-a_k|\leq
    |a_{n+k}-a_{n+k}^{(j)}|
    +|a_{n+k}^{(j)}-a_k^{(j)}|
    +|a_k^{(j)}-a_k|
    <\varepsilon.
\end{aligned}
\]
Thus $\bs a$ is $\cf_{\mathrm{ip}}^*$-recurrent, and hence distal by Theorem~\ref{thm:product-rec}.
Therefore $\bs a\in\mathscr D$.

Finally, $\mathscr D$ is closed under pointwise addition and multiplication.
It is also closed under complex conjugation, since the map $z\mapsto\overline z$ is continuous.
Moreover, all constant sequences belong to $\mathscr D$, and $\mathscr D$ is norm-closed.
Consequently, $\mathscr D$ is a unital commutative $C^*$-subalgebra of $\ell^\infty$.
\end{proof}

\begin{remark}
By Example~\ref{exam:polynomial}, together with Proposition~\ref{prop:mathscrD}, we can construct more sequences in $\mathscr D$ by applying continuous functions and passing to uniform limits.
These sequences can then be used to obtain weighted recurrence results through Theorem~\ref{thm:main-distal-points}.

For instance, let $P_1,\dotsc,P_r$ be real polynomials with $P_i(0)=0$, and let $\bs\nu^{(1)},\dotsc,\bs\nu^{(r)}\in c_0$.
Put
\[
    \bs j=(j_n)_n=(\underbrace{1,2,\dotsc,r},\underbrace{1,2,\dotsc,r},\dotsc) 
\]
and define
\[
    \lambda_n=e^{2\pi iP_{j_n}(n)}+\nu_n^{(j_n)}.
\]
For each $1\leq i\leq r$, let $\bs b^{(i)}=(b_n^{(i)})_n$ be the periodic $0$-$1$ sequence given by
\[
    b_n^{(i)}=
    \begin{cases}
        1, & j_n=i,\\
        0, & j_n\neq i.
    \end{cases}
\]
For each $i$, since $\bs b^{(i)}$ is periodic, we have $\bs b^{(i)}\in\mathscr D$. 
By Example~\ref{exam:polynomial}, $\bs e_{P_i}$ is distal. 
By Proposition~\ref{prop:mathscrD}, we obtain 
\[
    \bs\mu=\sum_{i=1}^r\bs b^{(i)}\bs e_{P_i}\in\mathscr D.
\]
Clearly, $\mu_0=1$, $\bs\lambda-\bs\mu\in c_0$, and $|\lambda_n|\to1$.
Consequently, by Theorem~\ref{thm:main-distal-points}, for every complex topological vector space $X$, every operator $T\colon X\to X$ and every family $\cf\subset\cf_{\mathrm{inf}}$ with the CuSP property, one has
\[
    \RecF(T)=\RecF^{\bs\lambda}(T).
\]
\end{remark}
\medskip 
\noindent \textbf{AI Declaration}:
This work grew out of the second author's Ph.D. research project, which began in September 2025 under the supervision of the first and third authors. 
For the study of hypercyclic vectors of weighted orbits in connection with this topic, we refer the reader to the preprint \cite{LRY26}.
The authors used AI tools solely to assist with language editing. 
No AI tools were used to derive mathematical results or construct proofs. 
All mathematical results and proofs presented in this paper were developed by the authors, who take full responsibility for the mathematical content.

\medskip 
\noindent \textbf{Acknowledgments}: 
The authors were partially supported by the National Key R\&D Program of China (2024YFA1013601, 2024YFA1013600), National Natural Science Foundation of China (12222110) and a grant from the Guangdong Provincial Department of Education (2025KCXTD013).

\end{document}